\documentclass[a4paper, 12pt]{article}
\usepackage{tikz}
\usetikzlibrary{arrows.meta}
\usepackage{cancel}
\usepackage[title]{appendix}

\usepackage{geometry} 
\usepackage{amsmath,amsfonts,amsthm,amssymb, mathtools, mathrsfs} 
\usepackage{enumitem} 
\usepackage{graphicx, float, subfig, overpic} 
\usepackage{titlesec} 
\usepackage[none]{hyphenat} 
\usepackage[font=small,labelfont=bf,tableposition=top]{caption}
\usepackage{todonotes, comment} 
\usepackage[normalem]{ulem}
\usepackage{authblk}
\usepackage{xcolor}

\usepackage{hyperref} 
\hypersetup{
	colorlinks=true,
	linkcolor=blue,
	citecolor=blue,
}

\definecolor{greenmunsell}{rgb}{0.0, 0.66, 0.47}

\definecolor{revteal}{RGB}{0,128,128}

\definecolor{olgab}{rgb}{1.0, 0.0, 0.5}
\definecolor{santiagob}{rgb}{0.0, 0.0, 1.0}
\definecolor{lucab}{RGB}{0, 1.0, 0}
\numberwithin{equation}{section}
\theoremstyle{plain}
\newtheorem{lemma}{Lemma}[section]
\newtheorem{corollary}[lemma]{Corollary}
\newtheorem{proposition}[lemma]{Proposition}
\newtheorem{remark}[lemma]{Remark}

\newtheorem{theorem}[lemma]{Theorem}

\newcommand{\R}{\mathbb{R}}

\newcommand{\C}{\mathcal{C}}
\newcommand{\T}{\mathbb{T}}
\newcommand{\Q}{\mathbb{Q}}
\newcommand{\Z}{\mathbb{Z}}
\newcommand{\A}{\mathbb{A}}

	\def\t{\theta}

	\def\d{\partial}

	\def\A{\mathbb A}

\definecolor{myGreen}{RGB}{0, 200, 0}
\definecolor{myOrange}{RGB}{255, 100, 0}
\definecolor{myYellow}{RGB}{255, 200, 0}
\definecolor{myBlue}{RGB}{0, 200, 255}
\definecolor{myPurple}{RGB}{126, 47, 142}

\title{\bf Essential curves of $2$-periodic points and rigidity for coin billiards in the grazing regime 
}

\author[1]{Luca Baracco}
\author[2]{Santiago Barbieri}
\author[1]{Olga Bernardi}
\affil[1]{Dipartimento di Matematica, Universit\`a degli Studi di Padova, Italy}
\affil[2]{Departament d'Inform\`atica, Matem\`atica Aplicada i Estad\'istica, \newline Universitat de Girona, Spain}

\begin{document}

\maketitle

\begin{abstract}
\noindent We study a rigidity property of the geodesic flow on the surface of a coin, i.e.\ a cylinder of small height $\ell>0$ built over a strongly convex planar domain $\Omega$ with smooth boundary. In the grazing regime, that is when $\ell \to 0^+$, this flow is the non-smooth counterpart of Birkhoff's flattening of a surface onto a planar billiard table. This kind of dynamics can also be studied by considering a discrete version of it, the so-called {\it coin billiard map}. We show that if, along a sequence $\ell_n\to0^+$, the coin billiard map admits essential curves that are filled by $2$-periodic points of rotation numbers $m_n/2$, with $m_n\in \Z$, then $\Omega$ has constant width, and $\Omega$ is a disk as soon as $m_n\neq1$ for infinitely many $n$. Moreover, up to subsequences, the curves must accumulate either on the circle of orthogonal bounces or on the boundary of the phase space. The second case, where the coin and classical dynamics differ substantially, is handled through an asymptotic expansion of a Jacobian determinant along $2$-periodic orbits, which is uniform with respect to the rotation number. As an application, we discuss some dynamical consequences for invariant curves close to the boundary of integrable coin billiards.
\end{abstract}

\section{Introduction}This paper is devoted to the study of a rigidity property of geodesic flows on cylinders of small height constructed over convex planar sets. Namely, given a strongly convex\footnote{Meaning that the curvature is everywhere strictly positive.}, bounded domain $\Omega\subset \R^2$, with smooth boundary, for $\ell>0$ we indicate by $\mathcal{C}(\Omega,\ell)$ the cylindrical prism (coin) of height $\ell$ having two copies of $\Omega$ as bases, and we denote by $\Phi(\Omega,\ell)$ the associated geodesic flow on its surface. For convenience, in the rest of this section the two copies of $\Omega$ at the bases of the cylinder will be labeled as $\Omega_1,\Omega_2$. Also, for any integer $m$, we denote by $\mathcal P(\Omega,\ell,m)$ the set of periodic orbits of $\Phi(\Omega,\ell)$ that cross both $\Omega_1$ and $\Omega_2$ and whose crossing points wind $m$ times around $\d\Omega$ along one period. The following result states a rigidity property imposed by the presence of a specific family of periodic orbits.
\begin{theorem}\label{th_intro}
If there exists a sequence $\ell_n\to0^+$ such that, for every $n$, there exists an integer $m_n$ such that, for any $x_1\in \d \Omega_1$, one has a periodic orbit $\mathcal O=\mathcal O(x_1,\Omega,\ell_n,m_n)\in \mathcal P(\Omega,\ell_n,m_n)$ and points $(X_1,X_2,x_2)\in \d \Omega_1\times  \d\Omega_2\times  \d\Omega_2$ such that
    \begin{enumerate}
        \item $\mathcal O$ crosses $\d\Omega_1\cup \d\Omega_2$ only at $x_1,X_1,X_2,x_2$;
        \item $(X_1,X_2,x_2)$ depends continuously on $x_1$,
    \end{enumerate}
    then $\Omega$ is a domain of constant width. If, moreover, $m_n\neq1$ for infinitely many $n$, then $\Omega$ is a disk.
\end{theorem}

\noindent  



\noindent Generally speaking, geodesic flows on cylinders of small heights -- this will henceforth be called the ``grazing regime" -- are interesting for three main reasons. 

\begin{enumerate}
\item They constitute a nonsmooth version of a classical problem relating classical billiard dynamics to geodesic flows, that was stated by G.D. Birkhoff in the 1920s. In Birkhoff's own words \cite[Pages 360-361]{Birkhoff_1927} and \cite[Page 169]{Birkhoff1927DynamicalSystems}: 

\vspace{5pt}

{\it Any dynamical system with two degrees of freedom is isomorphic with the motion of a particle on a smooth surface rotating uniformly about a fixed axis and carrying a conservative field of force with it. In particular if the surface is not rotating and if the field of force is lacking, the paths of the particle will
be geodesics. If the surface is now flattened to the form of a plane convex curve, the ``billiard ball problem'' results.} 

Focusing on the latter part of this process, when the surface is smooth, it is not a straight\-for\-ward
task to realise the flattening to a plane curve with equations which can readily be analysed. Considering instead the nonsmooth geodesic flow on the coin $\mathcal C(\Omega,\ell)$, we now have a homeomorphic copy of the sphere and we can define a discrete
map with precise equations depending on only one parameter $\ell>0$ -- called the coin (or puck) billiard map in the literature \cite{Bialy_2022,Barbieri_Clarke_2025,Drivas_Glukhovskiy_Khesin_2025} -- such
that, when $\ell\rightarrow 0^+$, its dynamics can be shown to converge to the classical billiard map on compact subsets of the phase space $\T\times (0,\pi)$. To make a comparison: the coin billiard map is a discrete version of the geodesic flow $\Phi(\Omega,\ell)$ on the coin $\mathcal C(\Omega,\ell)$, pretty much as the classical billiard map on a planar domain $\Omega$ is the discrete version of the geodesic flow on $\Omega$. It is important to stress that convergence of the coin billiard map to the classical one can only be ensured on compact subsets of the phase space; this technical aspect, which will play a relevant role in this work, is due to the fact that, as it is known, the phase space of the classical billiard map is the compact annulus $\T\times [0,\pi]:=\R/2\pi\Z \times [0,\pi]$, while the one of the coin billiard map is $\T\times (0,\pi)$, as the geodesic flow on the lateral surface of $\mathcal C(\Omega,\ell)$ is not well defined on the boundary $(\T\times \{0\})\cup (\T\times \{\pi\})$. 
\item Close to the boundary, the coin billiard map associated to $\Phi(\Omega,\ell)$ has the form of a ``generalized Chirikov's standard map'' with parameter $\ell > 0$ \cite{Barbieri_Clarke_2025}. The dynamics of the classical Chirikov standard map has been extensively studied in the small-parameter regime; see, for instance, \cite{Gelfreich1999,SearaVillanueva2000}.
\item The coin billiard map is a special case of a pensive billiard, in which the point of reflection is shifted along the boundary by a distance depending on the angle of incidence. A different choice of this delay describes the limiting motion of a point vortex dipole in a planar domain \cite{Drivas_Glukhovskiy_Khesin_2025}. For the dynamics of vortex dipoles in the half-plane, see also \cite{Khesin_Wang_2022}.
\end{enumerate}

\noindent Regarding the main interest of this problem, i.e. Birkhoff's planar limit of a geodesic flow on a two-dimensional surface, we observe that Theorem \ref{th_intro} is the ``grazing version'' of the following planar analogue

\begin{theorem}
    With the setting above, if, for any point $x_1\in \d \Omega$, there exists a point $X_1\in \d\Omega$, with $X_1\neq x_1$, and a periodic orbit of the classical billiard map that bounces only at $x_1$ and $X_1$, then $\Omega$ is a domain of constant width. 
\end{theorem}
\noindent
The proof of the planar statement above is immediate, whereas the one of Theorem \ref{th_intro} is not. As we shall see, this is due to the fact that, as we have mentioned above, when the height of the coin goes to zero, the coin billiard map associated with the geodesic flow $\Phi(\Omega,\ell)$ converges uniformly to the classical billiard map in $\Omega$ only in compact subsets of the phase space $\T\times (0,\pi)$. Informally speaking, for any small $\ell>0$, the presence of two small open strips around the boundary $\T\times\{0\}\cup \T\times \{\pi\}$ where the dynamics of the coin billiard map is substantially different from that of the classical billiard map is precisely the point that makes the proof of Theorem \ref{th_intro} non-trivial. In particular, the study of the dynamics in those strips requires a careful analysis that will be performed in the technical sections of the present work. \\

\noindent The paper is organized as follows. Section \ref{sec_setting} contains the definitions and the
main result (Theorem \ref{main}), of which Theorem \ref{th_intro} is a consequence. Section \ref{sec:integrability} is devoted to discussing a consequence of our main theorem for the integrability problem in the grazing regime (Corollary \ref{cor:integrability} and the related Proposition \ref{cor:islands-C0}). In Section \ref{sec_eq_mot} we write down the equations of motion of $2$-periodic orbits, and we show that, as $\ell\to0^+$, essential curves of $2$-periodic points must accumulate, in the Hausdorff topology, either on the circle $\T\times\{\pi/2\}$ or on one of the boundary circles $\T\times\{0\}$ and $\T\times\{\pi\}$, see Proposition \ref{lem_regimi}; in the first case, we easily conclude that $\Omega$ has constant width.
In Section~\ref{sec_bound_lim_reg}, we establish the uniform estimates needed to analyze the boundary limiting regimes. In Section~\ref{TEOREMA}, we show that accumulation on either boundary circle forces $\Omega$ to be the unit disk, and we complete the proof of Theorem~\ref{main}. The key ingredient is a uniform expansion of a Jacobian determinant (Proposition~\ref{prop:uniform}), which is proved in Section~\ref{sec:proof-det}. Finally, Appendix \ref{sec_technical} contains the proofs of some local expansions for short billiard chords, which
are long but not conceptually difficult. \\
~\newline
\textbf{Acknowledgements.} The authors are grateful to Alfonso Sorrentino for raising the question addressed in the main theorem of this paper. They also thank the University of Padova for its financial support of S.B.'s research stay in Padova. S.B. has been supported by the project DACA (Dinámica: Análisis, Computación, Aplicaciones) -- PID2025-174015NB-I00, granted by the Spanish State Research Agency (AEI), and by the financement SGR-Cat 2025 granted by the Generalitat de Catalunya.

\section{Setting and main result} \label{sec_setting}

Let $\Omega\subset\R^2$ be a bounded domain with $C^6$ boundary\footnote{$C^6$ regularity suffices for the expansions and remainder estimates established in Appendix~\ref{sec_technical}. In fact, the strongest regularity requirement comes from Lemma~\ref{lem:local-determinant}, whose proof involves the expansions of highest order and corresponding Taylor remainders. In particular, $\gamma\in C^6$ implies that the curvature is of class $C^4$, providing the regularity needed to control these remainders and obtain the uniform $O(\theta^6)$ error term.}. We normalize its perimeter to $2\pi$ and choose
a positively oriented arc-length parametrization for $\d \Omega$, namely
\[
\gamma:\R\longrightarrow\partial\Omega,
\qquad |\gamma'(x)|=1,
\qquad \gamma(x+2\pi)=\gamma(x).
\]
Throughout this work, $\Omega$ will be assumed to be strongly convex, i.e. the curvature $k(x)$ at $\gamma(x)$ will be strictly positive at every point. We denote the radius of curvature by 
$$\rho(x):=\frac1{k(x)}>0.$$
~\newline
\noindent For $\ell>0$, let $\mathcal C(\Omega,\ell)$ be the coin (cylinder) obtained by
joining two copies of $\overline\Omega$ by the lateral surface
$\partial\Omega\times[0,\ell]$. We consider the geodesic flow $\Phi(\Omega,\ell)$ on $\mathcal C(\Omega,\ell)$, that is the motion of a point that alternates between
straight segments on the two planar faces -- following the usual Birkhoff billiard law -- and geodesics on the lateral
surface. From a quantitative point of view, one can study this kind of dynamics by considering a discrete version of it, which is defined as
follows. We denote the standard torus and open annulus by, respectively,
\[
\T:=\R/(2\pi\mathbb Z),
\qquad \A:=\T\times(0,\pi).
\]
Due to the convexity of $\Omega$, the orbit of a point $(x,\theta)\in\A$, starting at
$\gamma(x)$ with angle $\theta$ measured from the positively oriented
tangent towards the interior, describes a planar segment inside one of the two bases $\Omega$ of the coin $\mathcal C(\Omega, \ell)$, and intersects $\d\Omega$ at a unique point $\gamma(X)\neq \gamma(x)$. At the endpoint $\gamma(X)$, the angle $\psi$ is the usual
billiard angle after reflection, so that we write
\[
T_0(x,\theta)=(X,\psi)
\]
for the classical billiard map on $\Omega$.  
\noindent Then, instead of reflecting inside $\overline{\Omega}$ with angle $\psi$ as in the case of a classical billiard motion, the point reflects on the lateral surface of $\mathcal C(\Omega,\ell)$, with the same angle of reflection $\psi$, measured with respect to the tangent vector at $\gamma(X)$, and travels along a geodesic of the lateral surface till it hits the other base of the coin, and the whole motion can repeat. After crossing the lateral surface, the arc-length coordinate changes
by $\ell\cot\psi$. A picture of an orbit is represented below.

\begin{figure}[h]
    \centering
    \includegraphics[width=0.7\linewidth]{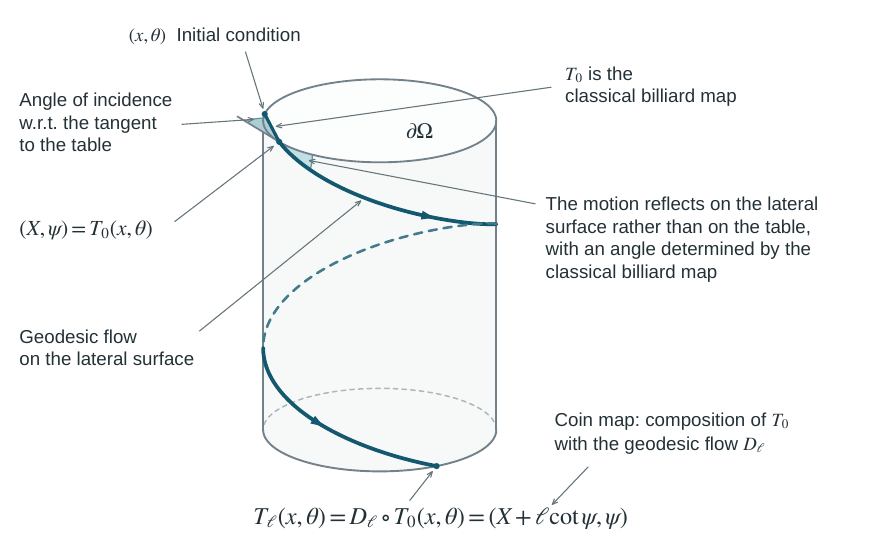}
    \caption{The coin billiard map.}
    \label{aggiornamento figura}
\end{figure}
\noindent 
Thus, one iteration of the coin billiard map $T_\ell$ associated to the geodesic flow on $\mathcal C(\Omega,\ell)$ is given by the composition 
\begin{equation}\label{eq_coin_billiard}
T_\ell:=T_\ell(\Omega,\ell)=D_\ell\circ T_0,
\qquad D_\ell(X,\psi):=(X+\ell\cot\psi,\psi).
\end{equation}
Clearly, the first coordinate in this formula is understood modulo $2\pi$. In order not to burden the notations, we will often not make any distinction between periodic maps and their lifts to $\R$: their use will be clear from the context. In particular, the lift of $T_0$ to $\R\times(0,\pi)$ is always chosen so that $x<X<x+2\pi$, and the lift of $T_\ell=D_\ell\circ T_0$ is defined accordingly; rotation numbers, as in Theorem \ref{main} below, are computed with respect to these lifts. 

\begin{remark}\label{rem:symplectic}
The map $T_\ell$ is exact symplectic with respect to
\[
\lambda=\cos\theta dx,
\qquad d\lambda=\sin\theta dx\wedge d\theta.
\]
Indeed, the classical billiard map is generated by
$h(x,X)=-\|\gamma(X)-\gamma(x)\|$, so that
$dh=\cos\theta\,dx-\cos\psi\,dX$, and
\[
D_\ell^*\lambda-\lambda
=-\ell\frac{\cos\theta}{\sin^2\theta}d\theta
=d\!\left(\frac{\ell}{\sin\theta}\right).
\]
Moreover, for fixed $\ell>0$, the displacement $\ell\cot\theta$ is unbounded near either boundary circle. Accordingly, $T_\ell$ is defined on $\A$ and does not extend continuously to its closure.
\end{remark}

\noindent We now recall the explicit generating function for $T_\ell$ in the grazing regime $\theta\to0^+$, as well as some properties that will be useful in the sequel.
\begin{remark}\label{rem:grazing-generating}
Fix $\ell>0$ and write $T_\ell(x,\theta) = D_\ell \circ T_0(x,\theta) = (y,\psi)$, so that
\[
(x,\theta)\stackrel{T_0}{\longmapsto}(X,\psi)\stackrel{D_\ell}{\longmapsto}(y,\psi),
 \qquad y=X+\ell\cot\psi,
\]
where $x<X<x+2\pi$. When $\theta\to0^+$, the displacement $y-x$ tends uniformly to $+\infty$ and $\partial_\theta y<0$ for $\theta$ sufficiently small, see \cite[end of Section~2.2 and discussion immediately following it] {Barbieri_Clarke_2025}. Thus, for $y-x>d_\ell$ with $d_\ell$ sufficiently large, $x$ and $y$ determine a unique orbit segment. Denote its intermediate
coordinate by $X=X(x,y)$. Then, denoting $h(x,X)=-\Vert\gamma(X)-\gamma(x)\Vert$, the corresponding generating function is
\[
h_\ell(x,y) := h(x,X)-\sqrt{\ell^2+(y-X)^2},
 \qquad X=X(x,y).
\]
Indeed, using $dh=\cos\theta\,dx-\cos\psi\,dX$, we obtain
\[
 dh_\ell=\cos\theta\,dx-\cos\psi\,dX
 -\frac{y-X}{\sqrt{\ell^2+(y-X)^2}}\,(dy-dX).
\]
Since $y-X=\ell\cot\psi$ and $\sin\psi>0$, we have
\[
 \frac{y-X}{\sqrt{\ell^2+(y-X)^2}}
 =\frac{\ell\cot\psi}{\ell/\sin\psi}
 =\cos\psi.
\]
The two terms involving $dX$ therefore cancel, giving
\[
 dh_\ell=\cos\theta\,dx-\cos\psi\,dy.
\]
In particular, $\partial_x h_\ell=\cos\theta$. For fixed $x$, the
initial angle $\theta=\theta(x,y)$ is obtained by inverting the map
$\theta\mapsto y(x,\theta)$, so $\partial_y\theta=1/\partial_\theta y$.
Hence
\[
 \partial_{xy}h_\ell
 =-\sin\theta\,\partial_y\theta
 =-\frac{\sin\theta}{\partial_\theta y}>0,
\]
where the inequality follows from $\partial_\theta y<0$ in the
grazing regime.
Moreover, $X(x+2\pi,y+2\pi)=X(x,y)+2\pi$, so $h_\ell$ is (diagonally) $2\pi$-periodic.
\end{remark}

\begin{figure}[h]
    \centering
    \includegraphics[width=0.25\linewidth]{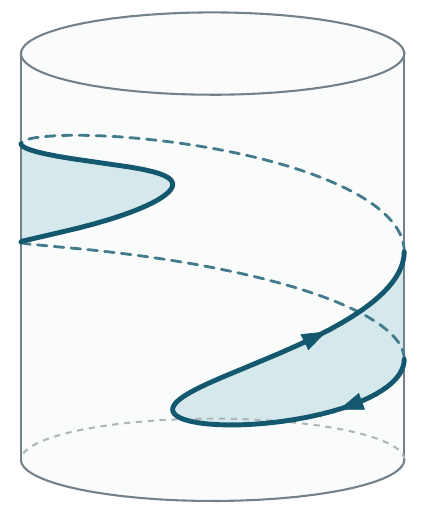}
    \caption{A contractible closed curve on $\mathbb{A}$ with surjective projection onto $\mathbb{T}$.}
    \label{fig:contractible-curve}
\end{figure}

{\noindent In the rest of this work, by an \emph{essential} curve we mean an embedded connected, continuous, closed curve $\mathscr{C}\subset\A$ that is not contractible in $\A$.

\begin{remark}
Every essential curve projects surjectively onto $\mathbb{T}$. The converse need not hold, as illustrated by the contractible simple closed curve in Figure~\ref{fig:contractible-curve}. Although Theorem~\ref{main} is stated for essential curves, its proof shows that the noncontractibility assumption can be replaced by the
weaker requirement that the projection onto $\T$ be surjective, with all other hypotheses unchanged.
\end{remark}}

\noindent  With the setting above, we can now state the main result of this work.

\begin{theorem}[Main]\label{main}
Let $\Omega\subset\R^2$ be a bounded, strongly convex domain with $C^6$ boundary. Suppose that there exist a sequence of positive numbers $\ell_n\to0^+$ and a sequence of integers $m_n$ such that, for each $n$, the associated coin billiard map $T_{\ell_n}$ admits an essential curve $\mathscr{C}_n\subset\A$ of rotation number $m_n/2$ consisting entirely of $2$-periodic points, namely:
\[
T_{\ell_n}^2(x,\theta)=(x+2m_n\pi,\theta)
\qquad\text{for every }(x,\theta)\in\mathscr{C}_n.
\]
Then
\begin{enumerate}
    \item if $m_n=1$ for infinitely many $n$, $\Omega$ is a domain of constant width;
    \item if $m_n\neq 1$ for infinitely many $n$, $\Omega$ is the unit disk.
\end{enumerate}
\end{theorem}

\begin{remark}\label{rem:intro-from-main}
  Theorem \ref{th_intro} in the introduction is a consequence of Theorem \ref{main}. Indeed, fix $n$. Each periodic orbit in the statement of Theorem \ref{th_intro} corresponds to a $2$-periodic point $(x_1,\theta_n(x_1))$ of $T_{\ell_n}$, where $\theta_n(x_1)$ is the angle of the first chord at $x_1$, and its rotation number is $m_n/2$ (with the lifts fixed above). Since $(X_1,X_2,x_2)$ depends continuously on $x_1$, so does the angle $\theta_n(x_1)$ of the chord joining $\gamma(x_1)$ to $\gamma(X_1)$; therefore the set $\mathscr C_n:=\{(x_1,\theta_n(x_1)) : x_1\in\T\}$ is the graph of a continuous function, hence an essential curve consisting of $2$-periodic points of rotation number $m_n/2$. Since the proof of Theorem \ref{main} doesn't use the invariance $T_{\ell_n}(\mathscr C_n)=\mathscr C_n$, its thesis applies.
\end{remark}

\section{Consequences on integrability} \label{sec:integrability}

\noindent The first result on the integrability of coin billiards is an analogue of M.~Bialy's celebrated theorem on the so-called ``total integrability'' for classical billiards \cite{Bialy_1993}: for each fixed $\ell>0$, if the phase space of the coin billiard map is foliated by homotopically non-trivial invariant
curves, then $\Omega$ is a disk \cite[Theorem~C]{Barbieri_Clarke_2025}. {In what follows, we consider the broader notion of global integrability inspired by the classical billiard in an ellipse. Namely, we require the phase space to admit a possibly singular foliation preserved by the coin billiard map, whose regular leaves are simple closed curves, either contractible or noncontractible.} The map may permute these leaves in finite cycles, so that each regular leaf is invariant under a suitable iterate. We also allow singular invariant level sets consisting of periodic orbits and separatrix connections, as in the elliptic billiard. Therefore, for any fixed $\ell>0$, \cite[Theorem~C]{Barbieri_Clarke_2025} rules out total integrability for noncircular tables, but does not by itself exclude global integrability in this broader sense. Moreover, it is also shown in \cite[Theorem B]{Barbieri_Clarke_2025} that, for a noncircular table and sufficiently large $\ell > 0$, the coin billiard map has ``Birkhoff zones of instability''\footnote{I.e., open invariant essential annuli containing no essential invariant curves of the map.}. In such a case, the map is therefore nonintegrable \cite[Corollary~F]{Barbieri_Clarke_2025}: indeed, in this setting the absence of essential invariant curves forces positive topological entropy \cite{Angenent_1992,Boyland_Hall_1987}, hence the map admits a horseshoe \cite{Katok_1980}. Moreover, there exist orbits accumulating on the boundary
of the phase space (see \cite[Corollaries~D and~E]{Barbieri_Clarke_2025}). On the other hand, whether the coin billiard on a noncircular table can be globally integrable in the grazing regime, that is, for small values of $\ell > 0$, remains an open question. Indeed, as we have already pointed out in the introduction, close to the boundary of $\A$ the coin billiard map has the form of a generalized standard map. The problem of integrability for this kind of maps is usually very hard to solve due to exponentially small splitting of separatrices of unstable equilibrium points \cite{Baldoma_GilRams_Martin_2026}. To give an example, the nonintegrability of Chirikov's standard map has been established after decades of tremendous effort  \cite{Lazutkin_2005}. More generally, it is still an open question whether there exist noncircular billiard tables for which the associated coin billiard map is globally integrable for \textit{some} value $\ell>0$ of the height. Actually, it is an open problem to find non-trivial examples of integrable pensive billiards (where the choice of the delay function is left free), as explained in \cite{Heidelberg_2025}. \\
~\newline
\noindent We begin by showing that every invariant essential curve of the coin billiard map \(T_\ell\) that passes sufficiently close to the boundary of $\mathbb{A}$ is the graph of a Lipschitz function. This holds even though \(T_\ell\) does not satisfy the twist condition on the whole phase space. This result will be useful in investigating the question of integrability in the grazing regime.

\begin{proposition} \label{corC_graph}
Fix $\ell>0$. For every sufficiently small $\delta\in(0,\pi)$ there exists $\eta\in(0,\delta)$ such that the following holds for every invariant essential curve \(\mathscr{C}\). If $\mathscr{C}$ meets $\T\times(0,\eta)$, then it is the graph of a Lipschitz function $\T\to(0,\delta)$. Similarly, if $\mathscr{C}$ meets $\T\times(\pi-\eta,\pi)$, then it is the graph of a Lipschitz function $\T\to(\pi-\delta,\pi)$.
\end{proposition}

\begin{proof}
In order not to burden notations, with slight abuse throughout the proof $T_\ell$ denotes the lift of the coin billiard map to $\mathbb{R}\times(0,\pi)$ fixed in Section~\ref{sec_setting}, and we still use $\mathscr{C}$ to denote the preimage of $\mathscr{C}$ under the covering projection. Set 
$$d(x,\theta):=\Pi_x T_\ell(x,\theta)-x.$$ 
For $(X,\psi)=T_0(x,\theta)$
we have $d=X-x+\ell\cot\psi$ and $0<X-x<2\pi$. Since $T_0$ fixes both
boundary circles pointwise, $d\to+\infty$ as $\theta\to0^+$ and $d\to-\infty$ as $\theta\to\pi^-$, uniformly in $x$. We define
\[
 A(a):=\inf_{\substack{x\in\T\\0<\theta\le a}}d(x,\theta),
 \qquad
 B(b):=\sup_{\substack{x\in\T\\b\le\theta<\pi}}d(x,\theta)
\]
and we also set
$$a := \min_{(x,\theta) \in \mathscr{C}}\theta, \qquad b := \max_{(x,\theta) \in \mathscr{C}}\theta.$$
By Poincaré's Theorem (see e.g. \cite[Proposition~4.3.5 and Definition~4.3.6]{Hasselblatt_Katok_2003}), all points of $\mathscr{C}$ have the same rotation number. We denote by $\nu_{\mathscr{C}}\in\mathbb{R}$ its representative determined by the lift $T_\ell$. \\
\indent Orient $\mathscr{C}$ so that the translation $\tau(x,\theta):=(x+2\pi,\theta)$ moves points forward, and take $p=(x_0,a)\in \mathscr{C}$. Then the vertical ray $I=\{x_0\}\times(0,a)$ lies in the invariant component below $\mathscr{C}$. By the definition of $A(a)$, if $j\in\Z$ satisfies $2\pi j<A(a)$,
then $T_\ell(I)$ lies strictly to the right of the line $x=x_0+2\pi j$. The open vertical segment $\tau^j I=\{x_0+2\pi j\}\times(0,a)$ separates the invariant component of the phase space that lies below $\mathscr C$ into two connected components. We call the one containing $\tau^{j-1}I$ the left component and the one containing $\tau^{j+1}I$ the right component. Since $T_\ell(I)$ approaches the lower boundary on the right and misses $\tau^j I$, its endpoint $T_\ell(p)$ lies on the part of $\mathscr{C}$ starting at $\tau^j p$. As $T_\ell$ preserves order on $\mathscr{C}$ and commutes with $\tau$, iteration gives $\nu_{\mathscr C}\ge j$ whenever $2\pi j<A(a)$. Similarly, the vertical segment from a point at height $b$ to the upper boundary gives $\nu_{\mathscr C}\le j$ whenever $2\pi j>B(b)$. Choose now $j_-,j_+\in\Z$ so that
\[
 2\pi j_-<A(a)\le 2\pi(j_-+1),
 \qquad
 2\pi(j_+-1)\le B(b)<2\pi j_+.
\]
Then $j_-\le\nu_{\mathscr C}\le j_+$, and hence
\begin{equation} \label{stima nr rot}
 A(a)-2\pi \le 2\pi j_- \le 2\pi\nu_{\mathscr C}
 \le 2\pi j_+ \le B(b)+2\pi.
\end{equation}
We may now decrease $\delta > 0$ so that the twist condition holds in both boundary strips of width $(0,\delta)$ and $(\pi-\delta,\pi)$. Choose $\eta\in(0,\delta)$ such that
\[
 A(\eta)>B(\delta)+4\pi,\qquad
 B(\pi-\eta)<A(\pi-\delta)-4\pi .
\] 
The preceding estimate yields $A(a)\le B(b)+4\pi$. Since $A$ and $B$ are nonincreasing, if $a<\eta$ and $b\ge\delta$, then
\[
 A(\eta)\le A(a)\le B(b)+4\pi\le B(\delta)+4\pi,
\]
contrary to the choice of $\eta$. Thus $b<\delta$ whenever $a<\eta$. Arguing in the same way, we conclude that $a>\pi-\delta$ whenever $b>\pi-\eta$. \\
\indent Finally, working again in the phase annulus, let \(U\) be the component of $\A\setminus\mathscr{C}$ adjacent to the boundary circle under consideration. Since $T_\ell$ preserves each boundary of $\A$, the set $U$ is invariant. Moreover, the bounds on $a$ and $b$ just proved show that both $\mathscr{C}$ and $U$ lie in the corresponding boundary strip, where $T_\ell$ satisfies the twist condition. Since $T_\ell$ also preserves area, the argument in the proof of Birkhoff's graph theorem \cite[Theorem~2.9.2]{Tabachnikov_1995} applies to $U$ and shows that its boundary $\mathscr{C}$ is the graph of a Lipschitz function.
\end{proof}

\noindent Theorem \ref{main} has consequences on the integrability of the coin billiard map.  In the grazing regime, we have the following result, which makes also use of the above Proposition \ref{corC_graph}.
\begin{corollary}\label{cor:integrability}
Let $\Omega\subset\R^2$ be a bounded, noncircular, strongly convex domain, with
$C^6$ boundary. Suppose that there exists a sequence $\ell_n\rightarrow 0^+$ such that, for each $n$, the coin billiard map $T_{\ell_n}$ on $\mathcal C(\Omega,\ell_n)$ is integrable. Then for every sufficiently large $n$ there exists $M_n>0$ such that, for every integer $m \geq M_n$, the map $T_{\ell_n}$ admits an essential invariant graph of rotation number $m/2$ that does not consist entirely of $2$-periodic points.
\end{corollary}

\begin{proof}
Fix $n$ and let $T_{\ell_n}$ still denote the lift of Section~\ref{sec_setting}. We first construct invariant graphs of all sufficiently large irrational rotation numbers and then obtain the rational ones by compactness. \\
\indent Choose a strip $U = \mathbb T\times(0,\delta_n)$ where the twist condition holds, and let $\eta_n\in(0,\delta_n)$ be given by Proposition~\ref{corC_graph}. By Remark~\ref{rem:grazing-generating}, the generating function $h_{\ell_n}(x,y)$ satisfies
\[
\cos\theta=\partial_x h_{\ell_n},\qquad
\cos\psi=-\partial_y h_{\ell_n},\qquad
\partial_{xy}h_{\ell_n}>0
\]
for $y-x>d_{\ell_n}$, where we take $d_{\ell_n}$ large enough so that the corresponding initial angles belong to $(0,\eta_n)$. To apply Aubry--Mather theory, we fix a compact interval $[a,b]\subset(d_{\ell_n},+\infty)$ and construct a generating function for a global twist map that agrees with $h_{\ell_n}$ whenever $y-x\in[a,b]$. The idea is to keep $h_{\ell_n}$ on a strip $\{y-x\in[a,b]\}$ (parallel to the diagonal and far from it, since $a>d_{\ell_n}$), to cut it off away from this strip, and to add a function of $y-x$ alone that vanishes on $[a,b]$ and restores a uniform twist where the cutoff destroys it. Throughout, we write $s=y-x$. \\
\indent Fix numbers
\[
d_{\ell_n}<a_2<a_1<a\leq b<b_1<b_2.
\]
Let $\chi\in C^\infty(\R)$ satisfy $0\leq\chi\leq1$, $\chi=1$ on $[a_1,b_1]$ and $\chi=0$ outside $(a_2,b_2)$, and set
\[
V(x,y):=
\begin{cases}
\chi(y-x)\,h_{\ell_n}(x,y), & y-x>d_{\ell_n},\\
0, & y-x\leq d_{\ell_n}.
\end{cases}
\]
Since $\operatorname{supp}\chi\subset[a_2,b_2]\subset(d_{\ell_n},+\infty)$, the function $V$ is smooth on $\R^2$. It is diagonally $2\pi$-periodic, because $h_{\ell_n}$ is (Remark~\ref{rem:grazing-generating}); it coincides with $h_{\ell_n}$ on the strip $\{y-x\in[a_1,b_1]\}$ and vanishes outside the strip $\{y-x\in(a_2,b_2)\}$. Being continuous, diagonally periodic and supported in a strip of bounded width, $V$ and its derivatives are bounded on $\R^2$; we set
\[
K:=\sup_{\R^2}|V_{xy}|<+\infty .
\]
Let now $\zeta\in C^\infty(\R)$ satisfy $0\leq\zeta\leq1$, $\zeta=0$ on $[a,b]$ and $\zeta=1$ outside $(a_1,b_1)$. Put $M:=K+1$ and define $g$ as the solution of $g''=M\zeta$ with $g(a)=g'(a)=0$, namely
\[
g(s):=M\int_a^s(s-t)\,\zeta(t)\,dt .
\]
Then $g\in C^\infty(\R)$ and $g''=M\zeta\geq0$. Since $\zeta=0$ on $[a,b]$, we have $g''=0$ there, hence $g$ is affine on $[a,b]$; together with $g(a)=g'(a)=0$, this gives
\begin{equation}\label{eq:g-vanishes}
g=g'=0\qquad\text{on }[a,b].
\end{equation}
Moreover $g$ is convex and attains its minimum $0$ on $[a,b]$, so $g\geq0$, $g'\geq0$ on $[b,+\infty)$ and $g'\leq0$ on $(-\infty,a]$. As $g''=M$ outside $(a_1,b_1)$, Taylor's formula at $b_1$ and at $a_1$ gives
\begin{equation}\label{eq:g-grows}
g(s)\geq\frac M2(s-b_1)^2\quad(s\geq b_1),\qquad g(s)\geq\frac M2(a_1-s)^2\quad(s\leq a_1).
\end{equation}
Finally, set
\[
\tilde h(x,y):=V(x,y)-g(y-x).
\]
It has the following properties.
\begin{itemize}
\item[$(a)$] \emph{Periodicity:} $\tilde h(x+2\pi,y+2\pi)=\tilde h(x,y)$, since both $V$ and $g(y-x)$ are diagonally periodic.
\item[$(b)$] \emph{Agreement with $h_{\ell_n}$:} if $y-x\in[a,b]$, then $V=h_{\ell_n}$ near $(x,y)$ (because $[a,b]\subset(a_1,b_1)$ and $\chi=1$ on $[a_1,b_1]$), and by \eqref{eq:g-vanishes}, $g(y-x)$ and its first derivatives vanish at $(x,y)$. Hence $\tilde h=h_{\ell_n}$, together with their first derivatives $\partial_x$ and $\partial_y$, on the strip $\{y-x\in[a,b]\}$.
\item[$(c)$] \emph{Uniform twist:} since $\partial_x\partial_y\bigl(g(y-x)\bigr)=-g''(y-x)$, we have
\[
\partial_{xy}\tilde h(x,y)=V_{xy}(x,y)+M\zeta(y-x).
\]
If $y-x\in(a_1,b_1)$, then $V=h_{\ell_n}$ near $(x,y)$, so $V_{xy}=\partial_{xy}h_{\ell_n}$. By Remark~\ref{rem:grazing-generating}, $\partial_{xy}h_{\ell_n}>0$ on the strip $\{y-x\in[a_1,b_1]\}\subset\{y-x>d_{\ell_n}\}$; being continuous and diagonally periodic, it has a positive minimum $c_0$ there (the strip is compact modulo diagonal translations). Since $\zeta\geq0$, this gives $\partial_{xy}\tilde h\geq c_0$. If instead $y-x\notin(a_1,b_1)$, then $\zeta(y-x)=1$ and $\partial_{xy}\tilde h\geq M-K=1$. Altogether,
\[
c\leq\partial_{xy}\tilde h\leq K+M\quad\text{on }\R^2,\qquad c:=\min\{c_0,1\}>0 .
\]
\item[$(d)$] \emph{Coercivity:} by \eqref{eq:g-grows} and since $V$ is bounded, $\tilde h(x,x+s)\leq\sup|V|-g(s)\to-\infty$ as $|s|\to+\infty$, uniformly in $x$.
\end{itemize}
By $(c)$, for every fixed $x$ the map $y\mapsto\partial_x\tilde h(x,y)$ is an increasing diffeomorphism of $\R$ onto $\R$. Hence the relations $p=\partial_x\tilde h(x,y)$, $P=-\partial_y\tilde h(x,y)$ define a diffeomorphism $(x,p)\mapsto(y,P)$ of $\R^2$ which, by $(a)$, commutes with $(x,p)\mapsto(x+2\pi,p)$: this is a global exact twist map of the cylinder generated by $\tilde h$. By $(b)$, any of its orbits $(x_j,p_j)_{j\in\Z}$ whose increments $x_{j+1}-x_j$ all lie in $[a,b]$ satisfies the same equations $p_j=\partial_x h_{\ell_n}(x_j,x_{j+1})=\cos\theta_j$, $p_{j+1}=-\partial_y h_{\ell_n}(x_j,x_{j+1})$ as an orbit of $T_{\ell_n}$. By $(a)$, $(c)$ and $(d)$, $\tilde h$ satisfies the hypotheses of the Aubry--Mather theorem.
We may therefore apply the Aubry-Mather theorem \cite[Theorem~8.1]{Gole} in its action-maximizing form. 
\indent Choose $R_n$ so that $2\pi R_n-4\pi>d_{\ell_n}$. For each irrational
$\nu>R_n$, apply the extension to $[a,b]=[2\pi\nu-4\pi,2\pi\nu+4\pi]$. By the Aubry-Mather theorem and the ordering estimate
\cite[Theorem~8.1 and Lemma~9.1]{Gole}, the extended map admits a lifted orbit $(x_j,p_j)_{j\in\mathbb Z}$ of rotation number $\nu$ such that
\[
 |x_{j+1}-x_j-2\pi\nu|\leq 2\pi
 \qquad\text{for every }j\in\mathbb Z.
\]
Every increment therefore lies in the interior of the strip where $\tilde h=h_{\ell_n}$. Since equations coincide there, this is an orbit of $T_{\ell_n}$ and $0<\theta_j<\eta_n$ for every $j$. \\
\indent By the integrability hypothesis, the projection of $(x_0,p_0)$ lies on a leaf $\mathscr{L}$ or on a singular level set. The latter is impossible: singular level sets consist of periodic orbits and of separatrix connections, that is, of orbits asymptotic to periodic orbits, and all these orbits have rational rotation number, whereas the orbit $(x_j,p_j)_{j\in\Z}$ has rotation number $\nu\notin\Q$. Hence $\mathscr L$ is a regular leaf. If $\mathscr{L}$ were contractible, the lift of $\mathscr{L}$ through $(x_0,p_0)$, still denoted by $\mathscr{L}$, would be compact and satisfy
\[
 T_{\ell_n}^q(\mathscr L)=\mathscr L+(2\pi k,0)
\]
for some $q \ge 1$ and $k\in\mathbb Z$. This would give $x_{jq}-x_0=2\pi jk+O(1)$ and hence $\nu=k/q$, a contradiction. Thus $\mathscr{L}$ is essential. 

As $\mathscr{L}$ meets $\mathbb T\times(0,\eta_n)$, Proposition~\ref{corC_graph} shows that $\mathscr{L}$ is an invariant Lipschitz
graph $\mathscr{C}_\nu\subset U$ of rotation number $\nu$. \\
\indent Fix now a rational $r>R_n$ and choose irrational numbers $R_n<\nu_-<r<\nu_+$ and $\nu_j\in(\nu_-,\nu_+)$ with $\nu_j\to r$. Graphs with distinct rotation numbers are disjoint, and the positive
twist in $p=\cos\theta$ orders them by rotation number. Hence all $\mathscr C_{\nu_j}$ lie in the compact invariant annulus bounded by $\mathscr C_{\nu_-}$ and $\mathscr C_{\nu_+}$, where the Birkhoff estimate
\cite[Proposition~12.3]{Gole} gives a common Lipschitz bound in $p$ and thus in $\theta$. By Arzel\`a--Ascoli, a subsequence converges uniformly to a Lipschitz invariant graph $\mathscr C_r$. The induced circle lifts also converge uniformly, so $\mathscr C_r$ has rotation number $r$ by \cite[Theorem~13.2]{Gole}. \\
\indent Finally, for the fixed $n$, choose an integer $M_n\geq3$ with $M_n/2>R_n$. We have obtained an essential invariant graph for every rotation number $m/2$ with $m\geq M_n$. Since $n$ was arbitrary, we may now apply rigidity. If the conclusion failed, there would be indices $n_j\to\infty$ and integers $m_j\geq M_{n_j}$ such that
every essential invariant graph of rotation number $m_j/2$ consisted entirely of points fixed by the second iterate on the cylinder. Choose one such graph for each $j$. Since $\ell_{n_j}\to0^+$ and
$m_j\geq3$, item~2 of Theorem~\ref{main} implies that $\Omega$ is a disk, contradicting the hypothesis.
\end{proof}

\noindent Corollary \ref{cor:integrability} implies, essentially, that if integrability exists in the grazing regime, then the associated foliation is not ``nice" near the boundary. This can be stated rigorously as follows.

\begin{proposition}\label{cor:islands-C0}
Under the setting of Corollary \ref{cor:integrability}, for every sufficiently large $n$, there exists $M_n'\geq M_n$ such that, for every integer $m\geq M_n'$, the map $T_{\ell_n}$ admits a nonempty open set $W$, whose closure intersects an essential invariant curve of rotation number $m/2$, such that every regular leaf of the foliation meeting $W$ is homotopically trivial, and no essential curve contained in a singular level set meets $W$ (as for the separatrices of the elliptic billiard, such a curve can meet the closure of $W$ only along $\partial W$).
\end{proposition}

\begin{proof}
Fix $n$ sufficiently large and let $T_{\ell_n}$ still denote the lift of Section~\ref{sec_setting}.
Write $U=\mathbb T\times(0,\delta_n)$ for the strip where the twist condition $\partial_\theta\Pi_xT_{\ell_n}<0$ holds, and let $\eta_n\in(0,\delta_n)$ be given by Proposition~\ref{corC_graph}. As in the proof of Proposition~\ref{corC_graph}, for an essential  invariant curve $\mathscr C$ let
$b=\max_{(x,\theta)\in\mathscr C}\theta$. By the estimate \eqref{stima nr rot} in that proof,
$2\pi\nu_{\mathscr C}\le B(b)+2\pi$. If $b\ge\eta_n$, then $B(b)\le B(\eta_n)$ because $B$ is nonincreasing. Hence
\begin{equation}\label{eq:star}
2\pi\nu_{\mathscr C}>B(\eta_n)+2\pi\ \Longrightarrow\ \mathscr C\subset\mathbb T\times(0,\eta_n).
\end{equation}
Choose $M_n'\ge M_n$ such that $\pi M_n'>B(\eta_n)+2\pi$.

Fix $m\ge M_n'$ and set $r=m/2$. Let $\mathscr C=\{(x,\xi(x)):x\in\mathbb T\}$ be the graph of rotation
number $r$ given by Corollary~\ref{cor:integrability}. Since $2\pi r=\pi m>B(\eta_n)+2\pi$, \eqref{eq:star} gives $\mathscr C\subset\mathbb T\times(0,\eta_n)\subset U$. Choose irrational numbers $R_n<\nu_-<r<\nu_+$ with $2\pi\nu_->B(\eta_n)+2\pi$. The proof of Corollary~\ref{cor:integrability} gives two invariant graphs $\mathscr C_{\nu_-},\mathscr C_{\nu_+}\subset U$ which are leaves of the foliation;
by \eqref{eq:star} they lie in $\mathbb T\times(0,\eta_n)$. They bound a compact invariant annulus $S\subset\mathbb T\times(0,\eta_n)$. Since graphs of distinct rotation numbers are disjoint and the twist is negative in $\theta$,
their rotation numbers are nonincreasing with height. Thus $\mathscr C\subset\operatorname{int}S$.
Let $E$ be the union of all essential invariant graphs contained in $S$, including its boundary
graphs. The uniform Lipschitz bound on $S$ \cite[Proposition~12.3]{Gole} and Arzel\`a--Ascoli show
that $E$ is closed, since a uniform limit of invariant graphs is again an invariant graph. \\
\indent For $z\in S$, let $\tilde z$ be any lift of $z$ and set
\[
\Delta(z) := \Pi_xT_{\ell_n}^2(\tilde z)-\Pi_x\tilde z-2\pi m .
\]
This is independent of the lift. Since $\mathscr C$ does not consist entirely of $2$-periodic points,
there exists $z_0=(x_0,\xi(x_0))\in\mathscr C$ with $\Delta(z_0)\neq0$. Indeed, if $\Delta(z)=0$ for $z\in\mathscr C$, then $T_{\ell_n}^2(z)\in\mathscr C$ (by invariance) has the same first coordinate as $z$ modulo $2\pi$, so, $\mathscr C$ being a graph, it coincides with $z$ on the cylinder. Without loss of generality, assume that $\Delta(z_0)>0$ (the case $\Delta(z_0)<0$ is analogous, using a strip below $\mathscr C$ and reversing the inequalities). By continuity, there are an open interval $I$
around $x_0$ and $\varepsilon>0$ such that
\[
B^+=\{(x,\theta):x\in I,\ \xi(x)<\theta<\xi(x)+\varepsilon\}\subset\operatorname{int}S,\qquad \Delta>0\ \text{on }B^+.
\]
The invariant area measure $\sin\theta\,dx\,d\theta$ is finite on $S$ and positive on open sets. We can
therefore apply Poincar\'e recurrence \cite[Theorem~6.1.9]{Hasselblatt_Katok_2003}, assuring that recurrent points are dense in $S$, and therefore choose a recurrent point $w=(x_w,\theta_w)\in B^+$. We claim that $w\notin E$. \\
\indent Suppose a point $z^*=(x^*,\theta^*)\in B^+$ belongs to $E$. By definition of $E$, there is then an essential
invariant graph $\mathscr C'\subset S$ through $z^*$. Write $\mathscr C'=\{(x,\xi'(x)):x\in\mathbb T\}$, denote its rotation number by $\sigma$, and let
$g(x)=\Pi_xT_{\ell_n}(x,\xi'(x))$ be the circle lift induced on $\mathscr C'$. By invariance of $\mathscr C'$,
the inequality $\Delta(x^*,\xi'(x^*))>0$ reads $g^2(x^*)>x^*+2\pi m$, where $x^*$ also denotes a lift of the
first coordinate of $z^*$. Since $g^2$ is increasing and commutes with translation by $2\pi$, induction gives $g^{2k}(x^*)>x^*+2\pi km$ for every $k\ge1$. Hence
\[
\sigma=\lim_{k\to\infty}\frac{g^{2k}(x^*)-x^*}{4\pi k}\ge\frac m2 .
\]
If $\sigma>m/2$, then $\mathscr C'$ and $\mathscr C$ are disjoint and monotonicity of the rotation numbers gives
$\sigma\le m/2$, a contradiction. Thus $\sigma=m/2$. If $z^*$ had period $q$, its rotation number would give
$g^{2q}(x^*)=x^*+2\pi qm$, contradicting the strict inequality above for $k=q$. Hence $z^*$ is nonperiodic
and therefore nonrecurrent by \cite[Theorem~13.4]{Gole}. This holds for every point of $E\cap B^+$.
Since $w$ is recurrent, it follows that $w\in B^+\setminus E$.

Let $W$ be the connected component of $\operatorname{int}S\setminus E$ containing $w$. Since $W$ is open and
relatively closed in $\operatorname{int}S\setminus E$, we have $\partial W\cap\operatorname{int}S\subset E$.
The vertical segment joining $w$ to $(x_w,\xi(x_w))\in\mathscr C$ must meet $\partial W$, since one endpoint
belongs to $W$ and the other to $E$. The entire segment lies in $\operatorname{int}S$ and, apart from its endpoint
on $\mathscr C$, in $B^+$. Thus $\partial W$ meets either $\mathscr C$ or $E\cap B^+$. In both cases, the preceding
argument shows that $\partial W$, hence the closure of $W$, meets an essential invariant graph of rotation
number $r=m/2$ ($\mathscr C$ itself, or the graph through a point of $E\cap B^+$, which has $\sigma=m/2$).

Finally, let $\mathscr L$ be a regular leaf of the foliation through a point of $W$. We claim that $\mathscr L$ is homotopically
trivial. Suppose, by contradiction, that $\mathscr L$ is homotopically non-trivial. Since $W\cap E=\emptyset$ and
$\mathscr C_{\nu_\pm}\subset E$, the leaf $\mathscr L$ is different from $\mathscr C_{\nu_\pm}$, hence disjoint from them, because distinct leaves are disjoint. As $\mathscr L$ is connected and meets $W\subset\operatorname{int}S$, we get $\mathscr L\subset\operatorname{int}S\subset\mathbb T\times(0,\eta_n)$. By the argument in the proof of Corollary~\ref{cor:integrability}, $T_{\ell_n}(\mathscr L)=\mathscr L$; hence, by Proposition~\ref{corC_graph}, $\mathscr L$ is the graph of a
Lipschitz function, so $\mathscr L$ is an essential invariant graph contained in $S$, and therefore $\mathscr L\subset E$. This
contradicts $\mathscr L\cap W\neq\emptyset$ and $W\cap E=\emptyset$.
Every regular leaf meeting $W$ is therefore homotopically trivial. Now let $\Gamma$ be an essential simple closed curve contained in a singular level set and invariant under some iterate of $T_{\ell_n}$, and suppose that $\Gamma$ meets $W$. Since $\Gamma$ and $\mathscr C_{\nu_\pm}$ lie on distinct level sets, $\Gamma$ is disjoint from $\mathscr C_{\nu_\pm}$, and, being connected, it is contained in $\operatorname{int}S$. By the argument in the proof of Corollary~\ref{cor:integrability}, $T_{\ell_n}(\Gamma)=\Gamma$, so, by Proposition~\ref{corC_graph}, $\Gamma$ is an essential invariant graph contained in $S$; hence $\Gamma\subset E$, contradicting $W\cap E=\emptyset$. By the arbitrariness of
$m\ge M_n'$, the statement follows.
\end{proof}

\noindent If, as in the elliptic billiard, the union of the singular level sets has empty interior, then the regular leaves meeting $W$ are dense in $W$, so that $W$ is filled, up to a nowhere dense set, by homotopically trivial leaves.FinallyFinally

\section{Equations of motion and possible limiting regimes}\label{sec_eq_mot}

Throughout this section, we consider the setting of section \ref{sec_setting}, in particular the
assumptions of Theorem \ref{main}. We first write down the equations of motion that any $2$-periodic point must satisfy, in general. Then, we study the two possible limiting regimes that a $2$-periodic motion on the curve $\mathscr C_n$ can display, when $\ell_n \rightarrow 0^+$. 

\subsection{Equations of motion}
\begin{figure}[h]
    \centering
    \includegraphics[width=0.6\linewidth]{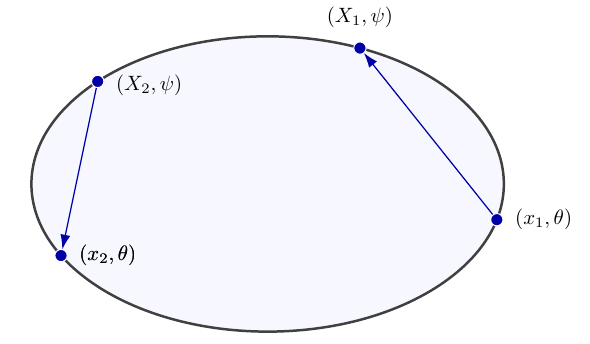}
    \caption{The $2$-periodic orbit of $(x_1,\t)$ on $\widehat \Omega$.}
    \label{figure_omega}
\end{figure}

For $\ell>0$, consider the coin $\C(\Omega, \ell)$, and suppose that $(x_1,\t)\in \mathbb A$ is a $2$-periodic point of $T_\ell$ of rotation number $m/2$, namely: 
$$T_\ell^2(x_1,\t)=(x_1+2m\pi,\t).$$
\noindent We call $\widehat \Omega$ the planar figure obtained by superposing the table at the top of $\C(\Omega, \ell)$ with the one at the bottom. Then, if we set 
\begin{align}\label{eq_orbita_2per}
    \begin{split}
        (X_1,\psi) := & \ T_0(x_1,\t)\\
        (X_2,\psi) := & \ T_\ell(x_1,\t) = D_\ell(X_1,\psi) \\
        (x_2,\t) := & \ D_\ell^{-1}(x_1 + 2m \pi,\t)=T_0(X_2,\psi),
    \end{split}
\end{align}
the orbit of $(x_1,\t)$ on $\widehat \Omega$ is given by (see Figure \ref{figure_omega})
 $$
 \dots (x_1,\t) \stackrel{T_0}{\longmapsto} (X_1,\psi)\stackrel{D_\ell}{\longmapsto} (X_2,\psi)\stackrel{T_0}{\longmapsto}(x_2,\t)\stackrel{D_\ell}{\longmapsto}(x_1 + 2m\pi,\t)\dots\ 
 $$

\noindent Now, for any $A \in \mathbb{R}$, we set
\begin{align}
    \begin{split}
        q_\ell(A):= \frac{A}{\sqrt{\ell^2+A^2}} 
    \end{split}
\end{align}
so that, for any angle $\alpha\in ]0,\pi[$, one has $q_\ell (\ell \cot \alpha)=\cos \alpha$. 
If we consider the generating function
$$h(x,X)=-\|\gamma(X)-\gamma(x)\|$$
of the classical billiard map, and we denote by $h_i$, with $i\in \{1,2\}$, the derivative with respect to the $i$-th variable, the next result holds.

\begin{lemma}\label{lem_zeri_Fl}
Let $(x_1,\theta)$ be a $2$-periodic point of $T_\ell$ of rotation number $m/2$, and let $X_1$, $X_2$, $x_2$ be defined by \eqref{eq_orbita_2per}. Then the point
$(x_1,X_1,x_2,X_2)$
is a zero of the function
$F_\ell:\R^4\rightarrow\R^4$ associating
\begin{equation}\label{eq_zeros_F}
\left(
\begin{matrix}
x_1\\
X_1\\
x_2\\
X_2
\end{matrix}
\right)
\stackrel{F_\ell}{\longmapsto}
\left(
\begin{matrix}
h_1(x_1,X_1)-q_\ell(x_1+2m\pi-x_2)\\
\\
h_2(x_1,X_1)+q_\ell(X_2-X_1)\\
\\
h_2(X_2,x_2)+q_\ell(x_1+2m\pi-x_2)\\
\\
h_1(X_2,x_2)-q_\ell(X_2-X_1)
\end{matrix}
\right).
\end{equation}
\end{lemma}

\begin{proof}
As $(x_1,\theta)$ is $2$-periodic and has
rotation number $m/2$, by construction
the following four relations must hold
(see also Figure \ref{figure_omega}):
\begin{equation}\label{eq_motion}
\begin{cases}
\cos\t =
h_1(x_1,X_1)=-h_2(X_2,x_2)
\\[2mm]
\cos\psi =
h_1(X_2,x_2)=-h_2(x_1,X_1)
\\[2mm]
X_2-X_1
=\ell\cot\psi
=\ell\displaystyle\frac{\cos\psi}
{\sqrt{1-\cos^2\psi}}
=-\ell\frac{h_2(x_1,X_1)}
{\sqrt{1-(h_2(x_1,X_1))^2}}
\\[3mm]
x_1+2m\pi-x_2
=\ell\cot\t
=\ell\displaystyle\frac{h_1(x_1,X_1)}
{\sqrt{1-(h_1(x_1,X_1))^2}}
\end{cases}
\end{equation}
where $h_i$ indicates differentiation with
respect to the $i$-th variable.
As $q_\ell(\ell\cot\alpha)=\cos\alpha$
for any angle $\alpha\in(0,\pi)$,
the four relations together imply that
$(x_1,X_1,x_2,X_2)$
is a zero of $F_\ell$.
\end{proof}

\subsection{Possible regimes as $\ell_n\to0^+$}
\label{sec:limiting-regimes}

We consider the compactified phase annulus
$\overline{\mathbb{A}} = \mathbb T\times[0,\pi]$,
endowed with the product metric
\[
d\bigl((x,\theta),(y,\varphi)\bigr)
:=
\max\{d_{\mathbb T}(x,y),|\theta-\varphi|\},
\]
where $d_{\mathbb T}$ is the usual distance on $\mathbb T$.
We denote the corresponding Hausdorff distance between nonempty
compact subsets of $\overline{\mathbb A}$ by $d_H$. \\
~\newline
\noindent This subsection is devoted to showing that $\ell_n \to 0^+$ admits a
subsequence along which the essential curves $\mathscr C_n$ converge in the Hausdorff topology to one fixed
circle among
\[
\mathbb T\times\{0\},
\qquad
\mathbb T\times\{\pi/2\},
\qquad
\mathbb T\times\{\pi\}.
\]
More precisely, we have the following
\begin{proposition}\label{lem_regimi}
With the setting above, there exist a
subsequence $\ell_{n_j} \to 0^+$ and a value
\[
\sigma_0\in\left\{0,\frac{\pi}{2},\pi\right\}
\]
such that
\[
d_H\bigl(
\mathscr C_{\ell_{n_j}},
\mathbb T\times\{\sigma_0\}
\bigr)\longrightarrow0.
\]
In particular, there exists a sequence $\delta_j\to0^+$ such that
\[
\mathscr C_{\ell_{n_j}}
\subset
\mathbb T\times
\bigl(
(\sigma_0-\delta_j,\sigma_0+\delta_j)\cap(0,\pi)
\bigr)
\]
for every $j$.
\end{proposition}

\noindent To prove the result, we first show where a sequence of \(2\)-periodic points accumulates in the interior of the phase cylinder.

\begin{lemma}\label{lem:interior-periodic-limit}
Consider $\ell_n\to0^+$ and, for any value of $n$, suppose that there exists a point $z_n\in\mathbb T \times (0,\pi)$ satisfying
$$
T_{\ell_n}^2(z_n)=z_n.
$$
If $z_n\to z=(x,\theta)\in\mathbb T \times (0,\pi)$, then
\[
T_0^2(z)=z,
\qquad
\theta=\frac{\pi}{2},
\]
where $T_0$ denotes the classical billiard map.
\end{lemma}

\begin{proof}
Recall that
\[
T_\ell=D_\ell\circ T_0,
\qquad
D_\ell(X,\psi):=(X+\ell\cot\psi,\psi).
\]
We first show that $T_\ell\to T_0$ uniformly on compact subsets
of $\mathbb A$, as $\ell\to0^+$. \\
\noindent Let $K \subset \mathbb A$ be a nonempty compact set. Since $T_0$
is continuous and maps $\mathbb{A}$ into itself, $T_0(K)$ is a
compact subset of $\mathbb{A}$. Thus
\[
M_K:=
\max_{w\in K}
\left|
\cot\bigl(\Pi_\theta(T_0(w))\bigr)
\right|
<+\infty.
\]
Consequently,
\[
{{\|T_\ell-T_0\|_{C^0(K)}
:=\sup_{w\in K}d\bigl(T_\ell(w),T_0(w)\bigr)
\leq \ell M_K \longrightarrow 0
\qquad\text{as }\ell\to0^+.}}
\]
\noindent Then, as $z_n\to z\in\mathbb T \times (0,\pi)$, local uniform convergence of $T_{\ell_n} $ to $T_0$, and
continuity of $T_0$ imply
\[
w_n:=T_{\ell_n}(z_n)=T_{\ell_n}(z_n)-T_{0}(z_n)+T_{0}(z_n)-T_0(z)+T_0(z)\longrightarrow w:=T_0(z).
\]
Also, since $w \in\mathbb A$, there exists a compact neighborhood
$K'\subset\mathbb A$ containing $w$ and $w_n$, for $n$ large enough. Therefore,
\[
\begin{aligned}
 d\bigl(T_{\ell_n}^2(z_n),T_0^2(z)\bigr) = &
d\bigl(T_{\ell_n}(w_n),T_0(w)\bigr) \\
\le  & d\bigl(T_{\ell_n}(w_n),T_0(w_n)\bigr)+d\bigl(T_{0}(w_n),T_{0}(w)\bigr) \\
\leq &\Vert T_{\ell_n}-T_0\Vert_{C^0(K')} 
+d\bigl(T_0(w_n),T_0(w)\bigr)
\longrightarrow 0\ .
\end{aligned}
\]
Using $T_{\ell_n}^2(z_n)=z_n$ and passing to the limit, we obtain
$
T_0^2(z)=z$. The classical billiard map has no fixed points in $\mathbb A$, hence $z$ belongs to a $2$-periodic orbit, which traverses the same chord in opposite directions. In particular, by the reflection law, the angle of incidence must always be equal to the angle of reflection along the orbit of $z$, that is $\theta=\pi/2$ at both extremities of the chord.
\end{proof}

\noindent We are now ready to prove Proposition~\ref{lem_regimi}. 

\begin{proof}[Proof of Proposition~\ref{lem_regimi}]
By standard topology, the space of nonempty compact subsets of the compactified phase annulus
$\overline{\mathbb{A}}$ is compact for the Hausdorff metric. Hence there exist a subsequence $\ell_{n_j}$ and a nonempty
compact subset $K\subset \overline{\mathbb A}$ such that
\begin{equation}\label{Hausdorff_conv}
d_H(\mathscr C_{\ell_{n_j}},K)\longrightarrow0\ .
\end{equation}
We claim that $K$ is connected. Indeed, suppose, for contradiction, that we could write
$K=K_1\cup K_2$, with $K_1$ and $K_2$ nonempty, disjoint
compact sets. Then, since $\operatorname{dist}(K_1,K_2)>0$, there would exist
open neighborhoods $U_1\supset K_1$, and $U_2\supset K_2$ such that $U_1\cap U_2=\varnothing$. Therefore, the Hausdorff convergence \eqref{Hausdorff_conv} would imply that, for
all sufficiently large $j$, the connected curve should satisfy both 
$\mathscr C_{\ell_{n_j}} \subset \left(U_1\cup U_2\right)$, and $\mathscr C_{\ell_{n_j}}\cap U_1\neq\varnothing$,  $\mathscr C_{\ell_{n_j}}\cap U_2\neq\varnothing$ . This is a contradiction, as $U_1, U_2$ are disjoint and $\mathscr C_{\ell_{n_j}}$ is connected by hypothesis. Hence, $K$ must be connected. \\
\indent Next, we show that
\[
K\subset
\mathbb T\times\left\{0,\frac{\pi}{2},\pi\right\}.
\]
To see this, choose a point $z=(x,\theta)\in K\cap\mathbb A$. By Hausdorff convergence,
there exist
\[
z_j\in\mathscr C_{\ell_{n_j}}
\qquad\text{such that}\qquad
z_j\longrightarrow z.
\]
Since, by assumption, the points of $\mathscr C_{\ell_{n_j}}$ are $2$-periodic, we have  
\[
T_{\ell_{n_j}}^2(z_j)=z_j,
\]
so that, by Lemma~\ref{lem:interior-periodic-limit}, either every point of $K$ lies on the boundary of
$\mathbb A$, or it has angular coordinate $\pi/2$, as claimed. \\
\indent Now, since $K$ is connected, its projection on the second coordinate is a connected
subset of the discrete set $\{0,\pi/2,\pi\}$. Therefore there
exists a single value
\[
\sigma_0\in\left\{0,\frac{\pi}{2},\pi\right\}
\]
such that
\[
K\subset\mathbb T\times\{\sigma_0\}.
\]
\indent It remains to show that $K=\mathbb T\times\{\sigma_0\}$ (in particular, that $K$ is homotopically non-trivial). Since every $\mathscr C_{\ell_{n_j}}$ is an essential curve, we have that
\[
\Pi_x(\mathscr C_{\ell_{n_j}})=\mathbb T
\]
for every $j$. 
Fix $x\in\mathbb T$ and choose
$
(x,\theta_j)\in\mathscr C_{\ell_{n_j}}
$.
After passing to a further subsequence, $\theta_j$ converges
to some $\theta_\infty\in[0,\pi]$. Hausdorff convergence gives
$(x,\theta_\infty)\in K$, and hence $\theta_\infty=\sigma_0$.
Since in this construction the choice of $x$ is arbitrary, we have
$
K=\mathbb T\times\{\sigma_0\}
$. \\
\indent Finally, set
\[
\delta_j:=
d_H\bigl(
\mathscr C_{\ell_{n_j}},
\mathbb T\times\{\sigma_0\}
\bigr)+\frac1j.
\]
Then $\delta_j>0$, $\delta_j\to0$, and every
$(x,\theta)\in\mathscr C_{\ell_{n_j}}$ satisfies
$
|\theta-\sigma_0|<\delta_j
$.
This concludes the proof.
\end{proof}

\begin{figure}[htbp]
    \centering
    \begin{minipage}[t]{0.49\linewidth}
        \centering
        \parbox[c][0.35\linewidth][c]{\linewidth}{%
            \includegraphics[width=\linewidth]{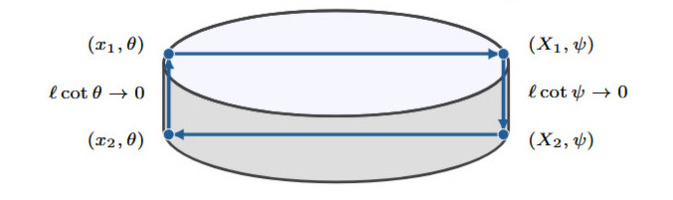}%
        }\par
        \caption{The near-orthogonal regime.}
        \label{orthogonal}
    \end{minipage}\hfill
    \begin{minipage}[t]{0.49\linewidth}
        \centering
        \parbox[c][0.35\linewidth][c]{\linewidth}{%
            \includegraphics[width=\linewidth]{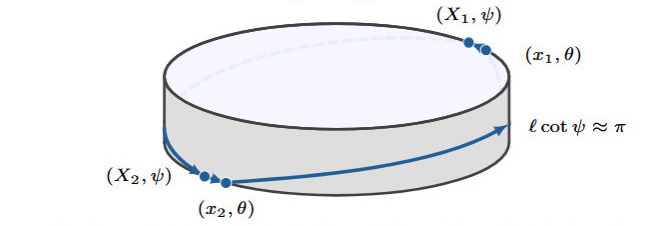}%
        }\par
        \caption{The small-angle regime.}
        \label{flat}
    \end{minipage}
\end{figure}

\noindent Figures~\ref{orthogonal} and~\ref{flat} illustrate the two limiting regimes as $\ell\to0^+$ (the regime $\theta\to\pi^-$ corresponds, by time reversal, to the small-angle regime $\theta\to0^+$, as proved in Lemma \ref{lem:reflection}). In the near-orthogonal regime, the lateral displacements tend to zero and the limiting orbit travels back and forth along a chord normal to $\partial\Omega$ at both endpoints. In the small-angle regime, the chords shrink to points. In the case $m=1$ shown in Figure~\ref{flat}, each lateral crossing advances the orbit by approximately half the perimeter.

\noindent An immediate consequence of Proposition \ref{lem_regimi} is the following
\begin{corollary}\label{cor:mneq1}
    With the setting of Theorem \ref{main} and of Proposition \ref{lem_regimi}, if $\sigma_0=\pi/2$, then $m_{n_j}=1$ for every sufficiently large $j$. Consequently, if $m_{n_j}\neq 1$ for infinitely many $j$, then only the boundary regime is possible in the statement of Proposition \ref{lem_regimi}, namely one has $\sigma_0\in \{0,\pi\}$.
\end{corollary}
\begin{proof}
  Assume that $\sigma_0=\pi/2$, and pick $z_j\in\mathscr C_{\ell_{n_j}}$ converging to some $z=(x,\pi/2)$. Working with the lifts fixed in Section \ref{sec_setting}, and denoting them with a hat, we can choose lifts $\widehat z_j\to\widehat z$, and we have $\widehat T_{\ell_{n_j}}^2(\widehat z_j)=\widehat z_j+(2m_{n_j}\pi,0)$. Then, the argument in the proof of Lemma \ref{lem:interior-periodic-limit} applies verbatim to the lifts, and gives $\widehat T_{\ell_{n_j}}^2(\widehat z_j)\to\widehat T_0^2(\widehat z)$. Again by Lemma \ref{lem:interior-periodic-limit}, the orbit of $z$ bounces back and forth along a chord joining $\gamma(x)$ to $\gamma(X)$, with $x<X<x+2\pi$, so that
  $$
  \widehat T_0^2(\widehat z)=\widehat z+\bigl((X-x)+(x+2\pi-X),0\bigr)=\widehat z+(2\pi,0).
  $$
  Hence $2m_{n_j}\pi\to2\pi$ and, the $m_{n_j}$ being integers, $m_{n_j}=1$ for every sufficiently large $j$. \end{proof}

\noindent In order not to burden notations, in the rest of this work we will relabel the subsequence of Proposition \ref{lem_regimi} as $\ell_n$, and we will write $\mathscr C_n:=\mathscr C_{\ell_n}$ for the associated subsequence of essential curves, and $m_n:=m_{n_j}$ for the corresponding integers. The value $\sigma_0$ will therefore be considered as fixed. 

\begin{remark}
We stress that the choice of a different subsequence may correspond to a different regime in the limit. Otherwise, we observe that, in the case where $\ell\mapsto\mathscr C_\ell$ is Hausdorff-continuous in 
$(0,\ell^\star)$, for some $\ell^\star > 0$, then there exists a unique
$\sigma_0\in\{0,\pi/2,\pi\}$ satisfying
\[
d_H\bigl(\mathscr C_\ell,\mathbb T\times\{\sigma_0\}\bigr)
\longrightarrow0
\qquad\text{as }\ell\to0^+.
\]
\end{remark}

\noindent In the rest of this subsection, we establish that if the essential curves converge to the central regime, then the table $\Omega$ has constant width.

\begin{corollary}\label{cor:central-regime}
Suppose that there exist sequences $\ell_n\to0^+$ and
$\delta_n\to0^+$ such that
\[
\mathscr C_{n}
\subset
\mathbb T\times
\left[
\frac{\pi}{2}-\delta_n,
\frac{\pi}{2}+\delta_n
\right].
\]
Then $\Omega$ is a domain of constant width.
\end{corollary}

\begin{proof}
Fix $x\in\mathbb T$. Since each $\mathscr C_{n}$ is essential, and its projection onto \(\mathbb T\) is surjective, we can choose
\[
z_n=(x,\theta_n)\in\mathscr C_{n}.
\]
By hypothesis we have
$
|\theta_n-\pi/2|\leq\delta_n
$, so that $z_n\to(x,\pi/2)$. Then,
Lemma~\ref{lem:interior-periodic-limit} yields
\begin{equation}\label{eq_2per}
T_0^2(x,\pi/2)=(x,\pi/2).
\end{equation}
Since $x$ is arbitrary, expression \eqref{eq_2per} implies that every inward normal chord is orthogonal
to the boundary at its other endpoint. \\
\indent To conclude, we parameterize $\partial\Omega$ by its outward normal
angle. Thus, let $r(\alpha)$ be the unique boundary point with
outward unit normal
\[
n(\alpha):=(\cos\alpha,\sin\alpha).
\]
Strong convexity ensures that this parametrization is smooth.
The orthogonality of every orbit chord to the tangent vectors at its endpoints implies that, for any $\alpha\in [0,2\pi)$, one has
\[
r(\alpha)-r(\alpha+\pi)=w(\alpha)n(\alpha),
\]
where $w(\alpha)>0$ is the width of $\Omega$ in the direction given by 
$n(\alpha)$. Differentiating this identity and taking the scalar product with
$n(\alpha)$ yields
\[
\bigl(r'(\alpha)-r'(\alpha+\pi)\bigr)\cdot n(\alpha)
=
w'(\alpha).
\]
Both $r'(\alpha)$ and $r'(\alpha+\pi)$ are orthogonal to
$n(\alpha)$ by construction, consequently
$w'(\alpha)=0
$ for every $\alpha$, and therefore $\Omega$ has constant width.
\end{proof}

\noindent 
In the next section, the remaining analysis will focus on subsequences converging to one of the two boundary circles.

\section{Analysis of the boundary limiting regime}\label{sec_bound_lim_reg}

In this section, with the setting of Theorem \ref{main} and of Proposition \ref{lem_regimi}, we consider the case in which the essential curves $\mathscr C_n$ accumulate on one of the two boundary circles $\T\times\{0\}$ and $\T\times\{\pi\}$, and we show that this forces the table $\Omega$ to be the unit disk. By Corollary \ref{cor:mneq1}, this is the only possible regime when $m_n\neq1$ for infinitely many $n$. In order not to burden notations, when $n$ is fixed we drop the index and we denote by $m$ the integer such that the $2$-periodic orbits under consideration have rotation number $m/2$. The starting point of our reasoning is the following simple observation.
\begin{lemma}\label{lem_inverse}
Given $\ell>0$, let $(x_1,\theta)$ be a $2$-periodic
point of $T_\ell$, and let
$z=(x_1,X_1,x_2,X_2)$ be the corresponding zero of
$F_\ell$ defined in Lemma \ref{lem_zeri_Fl}.
If $DF_\ell(z)$ is invertible, then
$(x_1,\theta)$ is an isolated $2$-periodic point
of $T_\ell$. In particular, $\det DF_\ell(z)=0$
at every point belonging to a non-trivial continuous
curve of $2$-periodic points.
\end{lemma}

\begin{proof}
If $DF_\ell(z)$ is invertible, the inverse
function theorem shows that $z$ is an isolated zero
of $F_\ell$. By Lemma \ref{lem_zeri_Fl}, the zeros
associated with nearby $2$-periodic points depend
continuously and injectively on those points.
Consequently, $(x_1,\theta)$ is isolated.
\end{proof}
\noindent
Thus, the Jacobian determinant must vanish
along every non-trivial curve of $2$-periodic points.
We shall combine this observation with uniform
asymptotic estimates near the boundary.

\subsection{The Jacobian determinant of $F_\ell$}

\noindent For any given $\ell>0$ and integer $m$, the Jacobian of the function $F_\ell$ can be computed directly from expression \eqref{eq_zeros_F}, by taking into account (see \eqref{eq_motion}) that
$$\ell \cot \t = x_1+2m\pi -x_2 \qquad \text{ and } \qquad \ell \cot \psi = X_2-X_1.$$ 
Namely, for $i=1,2$, we indicate by $\d x_i$ and by $\d X_i$ the columns corresponding to the derivatives with respect to the variables $x_i$, $X_i$ respectively. We obtain 

	\begin{align}\label{eq_DF}
		\begin{split}
			DF_\ell=\left(
			\begin{matrix}
				\d x_1 & \d X_1 & \d x_2 & \d X_2 \\
				---- &----& ----& ---- \\ \\
				h_{11}^{(1)} -\beta & h_{12}^{(1)} & \beta & 0 \\ \\
				h_{12}^{(1)} & h_{22}^{(1)} -\alpha & 0 & \alpha \\ \\
				\beta & 0 & h_{22}^{(2)} - \beta &  h_{12}^{(2)} \\ \\
				0 & \alpha & h_{12}^{(2)} & h_{11}^{(2)} - \alpha
			\end{matrix}
			\right) 
		\end{split}
	\end{align}

\noindent where we have set

\begin{equation}\label{eq:alfabeta}
\begin{aligned}
   \beta := & q'_\ell(A)|_{A = \ell \cot \theta} = \frac{d}{dA} \left( \frac{A}{\sqrt{\ell^2 + A^2}}\right)|_{A = \ell \cot \theta} = \frac{1}{\ell(1 + \cot^2 \theta)^{3/2}} = \frac{\sin^3 \theta}{\ell} \\
   \alpha := & q'_\ell(A)|_{A = \ell \cot \psi} = \frac{\sin^3 \psi}{\ell}
\end{aligned}
\end{equation}
and
$$h_{ij}^{(1)} := h_{ij}(x_1,X_1) \qquad \text{ and } \qquad h_{ij}^{(2)} := h_{ij}(X_2,x_2), \qquad i,j = 1,2.$$
If we define the quantities:
\begin{equation} \label{delta j}
\Delta_j := h_{11}^{(j)} h_{22}^{(j)} - (h_{12}^{(j)})^2, \qquad j = 1,2,
\end{equation}
\begin{equation} \label{kappa j}
K_1 := \alpha h_{11}^{(1)} + \beta h_{22}^{(1)} \quad , \qquad K_2 := \alpha h_{22}^{(2)} + \beta h_{11}^{(2)},
\end{equation}
together with the combination
\begin{equation} \label{c}
\mathcal{C} := \Delta_1 + \Delta_2 + h_{11}^{(1)} h_{11}^{(2)} + h_{22}^{(1)} h_{22}^{(2)} - 2 h_{12}^{(1)} h_{12}^{(2)}\ ,
\end{equation}
then, by a direct computation, one obtains the following formula for the determinant of the Jacobian $DF_\ell$:
\begin{equation} \label{formula determinante}
\text{det} (DF_\ell) = \Delta_1 \Delta_2 - K_1 \Delta_2 - K_2\Delta_1 + \alpha \beta \mathcal{C}.
\end{equation}

\noindent For convenience, in the rest of this section, for a fixed $x_1 \in \mathbb{R}$, we use the notation
\[
{\rho_1 := \rho(x_1),\qquad \rho_\pi := \rho(x_1 + \pi), \qquad \rho'_1 := \rho'(x_1), \qquad \rho'_\pi := \rho'(x_1 + \pi),}
\]
and
\[
{{\rho''_1 := \rho''(x_1),\qquad \rho''_\pi := \rho''(x_1 + \pi), \qquad \rho'''_1 := \rho'''(x_1), \qquad \rho'''_\pi := \rho'''(x_1 + \pi).}}
\]

\subsection{Uniform estimates close to the boundary}\label{sec:uniform}

\noindent We now study $\det(DF_\ell)$ at $2$-periodic orbits close to $\T\times\{0\}$. In this regime, the rotation number $m_n/2$ is positive for all sufficiently large $n$, as follows from the closure relation (\ref{eq:closing-mn}) below. The case of orbits close to $\T\times\{\pi\}$ will follow by reflection, as shown in Lemma \ref{lem:reflection}. Since the integers $m_n$ may be arbitrarily large, the estimates must be uniform in $m_n$. For this reason, we regard both the angle $\theta$ and the height $\ell$ as small parameters, and we adopt the following convention. Given two quantities $f$ and $g$ (possibly depending on $n$, on $x_1$ and on the orbit under consideration), with $g\geq0$, we write $f=O(g)$ if there exists a constant $C>0$ such that $|f| \leq C g$ for every sufficiently large $n$, where $C$ depends only on $\Omega$ (through $\rho$ and finitely many of its derivatives); in particular, $C$ is independent of the initial point $x_1$, of $n$ and of the integers $m_n$. 
Only the threshold beyond which these inequalities hold may depend on the sequence of orbits. \\
~\newline
\noindent In what follows, we shall repeatedly use the following classical expansions for a short chord, due to V.F. Lazutkin (see formulas (1.1) and (1.2) in \cite[p.~189]{Lazutkin_1973}). If a chord starts at $\gamma(x)$ with angle $\theta$ and ends at $\gamma(X)$, where it makes the angle $\psi$ with $\gamma'(X)$, then, as $\theta\to0^+$,
\begin{equation}\label{eq:local-increment-combined}
X
=
x + 2\rho\theta+\frac{4}{3}\rho\rho'\theta^2+O(\theta^3)
\end{equation}
and
\begin{equation}\label{eq:Lazutkin-combined}
\psi
=
\theta-\frac{2}{3}\rho'\theta^2
+
\left(
\frac{4(\rho')^2}{9}
-\frac{2\rho\rho''}{3}
\right)\theta^3
+O(\theta^4),
\end{equation}
where $\rho,\rho',\rho''$ are evaluated at $x$. By smoothness and compactness of $\d\Omega$, the remainders in \eqref{eq:local-increment-combined} and \eqref{eq:Lazutkin-combined} are bounded uniformly with respect to $x$; the same holds for the expansions of Proposition \ref{SVILUPPI hij} and Lemma \ref{lem:local-determinant} below.

\begin{lemma}\label{lem:uniform-apriori}
Fix $x_1\in\R$ and let $\ell_n\to0^+$. Suppose that, for each $n$,
there exist an integer $m_n$ and a $2$-periodic orbit of the coin
billiard map $T_{\ell_n}$ whose lift has the form
\[
(x_1,\theta)
\xrightarrow{T_0} (X_1,\psi)
\xrightarrow{D_{\ell_n}} (X_2,\psi)
\xrightarrow{T_0} (x_2,\theta)
\xrightarrow{D_{\ell_n}} (x_1+2m_n\pi,\theta),
\]
with $\theta\to0^+$ as $n\to+\infty$\footnote{We suppress the dependence
of $X_1,X_2,x_2,\theta,\psi$ on $n$.}.
Write $\ell=\ell_n$ and set $\delta:=X_2-x_1-m_n\pi$. Then the
following assertions hold.
\begin{itemize}
\item[$(i)$] For all sufficiently large $n$, we have $m_n\geq1$ and
\[
\theta\leq\frac{3\ell}{\pi},
\qquad
\psi=\theta-\frac23\rho'_1\theta^2+O(\theta^3).
\]
\item[$(ii)$] As $n\to+\infty$,
\[
\delta
=\bigl(\rho_1-\rho(x_1+m_n\pi)\bigr)\theta
 +\frac{\rho'_1}{3}\ell+O(\ell^2).
\]
\item[$(iii)$] If $m_n$ is odd for infinitely many $n$, then $\rho'(x_1+\pi)=-\rho'(x_1)$. If $m_n$ is even for infinitely many $n$, then $\rho'(x_1)=0$ and $\delta=O(\ell^2)$ along that subsequence.
\end{itemize}
\end{lemma}

\begin{proof} $(i)$ Applying \eqref{eq:Lazutkin-combined} to the first chord gives
\[
\psi=\theta-\frac23\rho'_1\theta^2+O(\theta^3).
\]
In particular, $\psi\to0^+$ and $\psi\geq\theta/2$ for all sufficiently
large $n$. By the choice of lift of $T_0$, the chord increments
$X_1-x_1$ and $x_2-X_2$ are both positive. By
\eqref{eq:local-increment-combined}, applied to each chord, both
increments tend to zero.

The two lateral displacements are $X_2-X_1=\ell\cot\psi$ and
$x_1+2m_n\pi-x_2=\ell\cot\theta$. Adding the four displacements
gives the closure relation
\begin{equation}\label{eq:closing-mn}
\ell\cot\theta+\ell\cot\psi+(X_1-x_1)+(x_2-X_2)=2m_n\pi.
\end{equation}
Since $\theta,\psi\in(0,\pi/2)$ for all sufficiently large $n$,
every term on the left-hand side is positive. Hence $m_n\geq1$.
Moreover, using $\cot t\leq 1/t$ for $0<t<\pi/2$ and
$\psi\geq\theta/2$, we obtain
\[
2\pi\leq 2m_n\pi
\leq \frac{3\ell}{\theta}+(X_1-x_1)+(x_2-X_2).
\]
The sum of the two chord increments is at most $\pi$ for all
sufficiently large $n$, which gives $\theta\leq 3\ell/\pi$.

\medskip
\noindent
$(ii)$ By the definition of $\delta$ and the identity
$X_2=X_1+\ell\cot\psi$, we have
\[
\delta=(X_1-x_1)+\ell\cot\psi-m_n\pi.
\]
Subtracting half of \eqref{eq:closing-mn} gives
\begin{equation}\label{delta}
\delta=\frac12\bigl[(X_1-x_1)-(x_2-X_2)\bigr]
       +\frac{\ell}{2}(\cot\psi-\cot\theta).
\end{equation}
Applying \eqref{eq:local-increment-combined} to the two chords and
using $\theta=O(\ell)$ and $\psi=\theta+O(\theta^2)$, we obtain
\begin{align}
X_1-x_1
  &=2\rho_1\theta+O(\ell^2), \label{diffX1}\\
x_2-X_2
  &=2\rho(X_2)\psi+O(\psi^2)
   =2\rho(X_2)\theta+O(\ell^2). \label{diffX2}
\end{align}
The expansion of $\psi$ in $(i)$ also gives
\begin{equation}\label{diffcottheta}
\cot\psi-\cot\theta
=\frac{\sin(\theta-\psi)}{\sin\theta\sin\psi}
=\frac23\rho'_1+O(\theta).
\end{equation}
Substitution into \eqref{delta} yields
\begin{equation}\label{delta2}
\delta=(\rho_1-\rho(X_2))\theta+\frac{\rho'_1}{3}\ell+O(\ell^2).
\end{equation}
In particular, $\delta=O(\ell)$, since $\rho$ is bounded and
$\theta=O(\ell)$. As $X_2=x_1+m_n\pi+\delta$ and $\rho'$ is bounded,
\begin{equation}\label{rhox2}
\rho(X_2)=\rho(x_1+m_n\pi)+O(\ell).
\end{equation}
Using \eqref{rhox2} into \eqref{delta2} proves $(ii)$.

\medskip
\noindent
$(iii)$ Applying \eqref{eq:Lazutkin-combined} at the starting point
of each chord gives
\[
\psi=\theta-\frac23\rho'_1\theta^2+O(\theta^3),
\qquad
\theta=\psi-\frac23\rho'(X_2)\psi^2+O(\psi^3).
\]
Adding the two identities, using $\psi^2=\theta^2+O(\theta^3)$,
and dividing by $\theta^2$, we find
\begin{equation}\label{rhoprimo}
\rho'_1+\rho'(X_2)=O(\theta)=O(\ell).
\end{equation}
Since $\delta=O(\ell)$ and $\rho''$ is bounded, it follows that
\[
\rho'(x_1)+\rho'(x_1+m_n\pi)=O(\ell_n).
\]
\noindent We conclude the proof by discussing the cases $m_n \ge 1$ odd and even. If $m_n$ is odd for infinitely many $n$, then along that subsequence
the left-hand side equals $\rho'(x_1)+\rho'(x_1+\pi)$ by
$2\pi$-periodicity. Letting $n\to+\infty$ gives $\rho'(x_1+\pi)=-\rho'(x_1)$. If $m_n$ is even for infinitely many $n$, the left-hand side equals $2\rho'(x_1)$ along that subsequence. Letting $n\to+\infty$ now gives
$\rho'(x_1)=0$. Since also $\rho(x_1+m_n\pi)=\rho_1$ for even $m_n$, both first-order terms in $(ii)$ vanish, and hence
$\delta=O(\ell^2)$ along the same subsequence.
\end{proof}

\noindent
In the even case, if the orbits of Lemma~\ref{lem:uniform-apriori} exist for every $x_1\in\T$ (as happens along an essential curve, which projects surjectively onto $\T$), thenLemma~\ref{lem:uniform-apriori}~$(iii)$ already yields $\rho'\equiv0$. Thus, only the odd case requires
a determinant expansion.

\begin{proposition}\label{prop:uniform}
Under the assumptions of
Lemma~\ref{lem:uniform-apriori}, suppose that the
integers $m_n$ are odd and that
$\rho'(x+\pi)=-\rho'(x)$ for every $x\in\T$.
Let $z_n=(x_1,X_1,x_2,X_2)$ be the point associated
with the orbit. Then
\begin{equation}\label{eq:det-uniform}
\det\bigl(DF_{\ell_n}(z_n)\bigr)
=\theta^8\left[
-\frac{\rho'_1\rho'''_1+(\rho''_1)^2}
{9\rho_1\rho_\pi}+O(\ell_n)\right].
\end{equation}
The constant in the $O(\ell_n)$ term
depends only on $\Omega$ and is uniform in $x_1$,
$n$, and $m_n$.
\end{proposition}

\begin{proof}
The expansion is established in
Section~\ref{sec:proof-det}.
\end{proof}

\section{Proof of the main Theorem \ref{main}} \label{TEOREMA}

 The boundary regimes $\sigma_0=0$ and $\sigma_0=\pi$
are related by the following symmetry.

\begin{lemma}\label{lem:reflection}
Let $I(x,\theta):=(x,\pi-\theta)$, and define the
homeomorphism $\Psi:=I\circ T_0$, so that
$\Psi(x,\theta)=(X,\pi-\psi)$ whenever
$T_0(x,\theta)=(X,\psi)$.
Then, for every $\ell>0$, the following properties hold:
\begin{itemize}

\item[$(i)$] Conjugacy through $\Psi$ of $T_\ell$
is equivalent to time reversal, namely
\[
\Psi\circ T_\ell\circ\Psi^{-1}=T_\ell^{-1};
\]

\item[$(ii)$] if $(x,\theta)$ is a $2$-periodic
point of $T_\ell$ of rotation number $m/2$,
then $\Psi(x,\theta)$ is a $2$-periodic point
of $T_\ell$ of rotation number $(2-m)/2$. In particular, $2-m$ has the same
parity as $m$;

\item[$(iii)$]
For every $\delta>0$ there exists $\varepsilon=\varepsilon(\delta)>0$, with $\varepsilon(\delta)\to0^+$ as $\delta\to0^+$, such that
\[
\Psi\bigl(\T\times(\pi-\delta,\pi)\bigr)
\subset\T\times(0,\varepsilon(\delta)).
\]
\end{itemize}
\end{lemma}

\begin{proof}
$(i)$ If $T_0(x,\theta)=(X,\psi)$, the same chord,
travelled in the opposite direction, leaves
$\gamma(X)$ making the angle $\pi-\psi$ with
$\gamma'(X)$, and reaches $\gamma(x)$ making
the angle $\pi-\theta$ with $\gamma'(x)$.
In other words,
$T_0(X,\pi-\psi)=(x,\pi-\theta)$,
namely $T_0\circ I\circ T_0=I$.
Since $I$ is an involution, this gives the
classical reversibility relation
\[
I\circ T_0\circ I=T_0^{-1}.
\]
Similarly, since $\cot(\pi-\theta)=-\cot\theta$,
we can write
\begin{equation}\label{IDI}
I\circ D_\ell\circ I(x,\theta)
=I\bigl(x+\ell\cot(\pi-\theta),\pi-\theta\bigr)
=(x-\ell\cot\theta,\theta)
=D_\ell^{-1}(x,\theta).
\end{equation}
As $T_\ell=D_\ell\circ T_0$ and
$\Psi^{-1}=T_0^{-1}\circ I$, we obtain
\[
\begin{aligned}
\Psi\circ T_\ell\circ\Psi^{-1} =I\circ T_0\circ D_\ell\circ I =(I\circ T_0\circ I)\circ(I\circ D_\ell\circ I) =T_0^{-1}\circ D_\ell^{-1}=T_\ell^{-1}.
\end{aligned}
\]

$(ii)$ We work with the lifts fixed in
Section \ref{sec_setting}, denoted with a hat,
and with the lift
$\widehat I(x,\theta)=(x,\pi-\theta)$ of $I$;
we set $\widehat\Psi:=\widehat I\circ\widehat T_0$
and $\tau(x,\theta):=(x+2\pi,\theta)$.
If $\widehat T_0(x,\theta)=(X,\psi)$, then
$x<X<x+2\pi$ because of the way the lift
was constructed.
Similarly, the first component of
$\widehat T_0(X,\pi-\psi)$ lies in the open
interval $(X,X+2\pi)$ and, by the motion
on the reversed chord studied in the proof
of $(i)$, it is congruent to $x$ modulo $2\pi$;
since, by construction, the initial point
satisfied $x\in(X-2\pi,X)$, then
\begin{equation}\label{riflesso1}
\Pi_x\widehat T_0(X,\pi-\psi)=x+2\pi.
\end{equation}
Also, one has
\begin{equation}\label{riflesso2}
\Pi_\theta\widehat T_0(X,\pi-\psi)=\pi-\theta
\end{equation}
because of the reflection law at $x$.
Putting together \eqref{riflesso1} and
\eqref{riflesso2}, one obtains
$\widehat T_0\circ\widehat I\circ\widehat T_0
=\tau\circ\widehat I$, that is
\begin{equation}\label{tgv}
\widehat I\circ\widehat T_0\circ\widehat I
=\tau\circ\widehat T_0^{-1}.
\end{equation}
Arguing as in the proof of point $(i)$,
by \eqref{IDI} and \eqref{tgv}, we obtain
\[
\widehat\Psi\circ\widehat T_\ell
\circ\widehat\Psi^{-1}
=\tau\circ\widehat T_\ell^{-1},
\]
hence, as $\tau$, by construction, commutes
with all the lifts, we can write
\begin{equation}
\widehat\Psi\circ\widehat T_\ell^{\,2}
=\tau^2\circ\widehat T_\ell^{-2}
\circ\widehat\Psi.
\end{equation}
Now let $z\in\A$ be a $2$-periodic point
of rotation number $m/2$, namely
$\widehat T_\ell^{\,2}(z)=z+(2m\pi,0)$.
Since $\widehat\Psi$ commutes with $\tau$,
the previous relation evaluated at $z$ gives
\[
\widehat\Psi(z)+(2m\pi,0)
=\widehat T_\ell^{-2}\bigl(\widehat\Psi(z)\bigr)
+(4\pi,0),
\]
namely
\[
\widehat T_\ell^{\,2}\bigl(\widehat\Psi(z)\bigr)
=\widehat\Psi(z)+\bigl(2(2-m)\pi,0\bigr).
\]
Thus $\Psi(z)$ is a $2$-periodic point
of $T_\ell$ of rotation number $(2-m)/2$.

$(iii)$
{Since $\partial\Omega$ is strongly
convex, it is well known that $T_0$ extends
to a homeomorphism of the closed annulus
$\overline{\A}:=\T\times[0,\pi]$
that restricts to the identity on the boundary
$\left(\T\times\{0\}\right)\cup
\left(\T\times\{\pi\}\right)$.
Then $\Psi:=I\circ T_0$ is uniformly continuous
on $\overline{\A}$ and swaps
$\T\times\{\pi\}$ with $\T\times\{0\}$.
The conclusion follows from uniform continuity.}
\end{proof}

\noindent
As a consequence of Lemmas \ref{lem_inverse},
\ref{lem:uniform-apriori} and
\ref{lem:reflection} and of Proposition
\ref{prop:uniform}, we obtain the following
Corollary which, together with Proposition
\ref{lem_regimi} and Corollaries
\ref{cor:mneq1} and \ref{cor:central-regime},
implies the main Theorem \ref{main}.

\begin{corollary}\label{cor:boundaries regime} Let $\ell_n\to0^+$, let $m_n$ be a sequence of integers and, for each $n$, let $\mathscr C_{n}$ be an essential curve of rotation number $m_n/2$ consisting of $2$-periodic points of $T_{\ell_n}$, as in Theorem \ref{main}. Suppose that there exist a sequence
$\delta_n\to0^+$ and a value $\sigma_0\in\{0,\pi\}$ such that
\[
\mathscr C_{n}
\subset
\mathbb T\times
\bigl(
(\sigma_0-\delta_n,\sigma_0+\delta_n)
\cap(0,\pi)
\bigr).
\]
Then $\Omega$ is the unit disk.
\end{corollary}

\begin{proof}
We first reduce to the case $\sigma_0=0$. If $\sigma_0=\pi$, we replace $\mathscr C_{n}$ by $\Psi(\mathscr C_{n})$, where $\Psi$ is the homeomorphism of Lemma~\ref{lem:reflection}. Since $\Psi$ is a homeomorphism of $\A$, the curve $\Psi(\mathscr C_{n})$ is again essential; by Lemma~\ref{lem:reflection}~$(ii)$, it consists of $2$-periodic points of rotation number $(2-m_n)/2$, and $2-m_n$ has the same parity as $m_n$; by Lemma~\ref{lem:reflection}~$(iii)$, it is contained in $\T\times(0,\varepsilon(\delta_n))$, with $\varepsilon(\delta_n)\to0^+$. Hence the new sequence satisfies the assumptions of the corollary with $\sigma_0=0$, and from now on we assume $\sigma_0=0$.(If, as observed in the remark following the definition of essential curves in Section~\ref{sec_setting}, the curves are only assumed to project surjectively onto $\T$, then $\Psi(\mathscr C_{n})$ need not do so. In that case one argues pointwise: for $x\in\T$ and $(x,\theta_n)\in\mathscr C_{n}$, the first coordinates of $\Psi(x,\theta_n)$ converge to $x$; since the estimates of Lemma~\ref{lem:uniform-apriori} and Proposition~\ref{prop:uniform} are uniform in the base point, the argument below applies at these points, and the conclusions hold at $x$ by continuity of $\rho'$, $\rho''$, $\rho'''$.)
Passing to a subsequence, we may assume that the integers $m_n$ have constant parity. If $m_n$ is even, Lemma~\ref{lem:uniform-apriori}~$(iii)$ and the fact that the essential curves project surjectively on $\mathbb{T}$ yield $\rho'(x)=0$ for every $x\in \mathbb{T}$, so $\Omega$ is the unit disk. It remains to consider the odd case.
For every $x\in \mathbb{T}$, Lemma~\ref{lem:uniform-apriori}~$(iii)$ gives $\rho'(x+\pi)=-\rho'(x)$, so Proposition~\ref{prop:uniform} applies. Fixing $x\in \mathbb{T}$
and applying \eqref{eq:det-uniform} to the points
$(x,\theta_n)$, we obtain
\[
0=\frac{\det DF_{\ell_n}(z_n)}{\theta_n^8}
=-\frac{\rho'(x)\rho'''(x)+(\rho''(x))^2}
{9\rho(x)\rho(x+\pi)}+O(\ell_n).
\]
Letting $n\to+\infty$ and using the positivity
of $\rho$, we conclude that
\[
\rho'(x)\rho'''(x)+(\rho''(x))^2=0, \qquad x \in \mathbb{T}.
\]
By continuity, this holds for all $x\in\T$;
hence
\[
\frac{d^2}{dx^2}\bigl(\rho'(x)^2\bigr)=0.
\]
Since $\rho'^2$ is periodic, it is constant.
It vanishes at a maximum of $\rho$, so
$\rho'\equiv0$. The boundary therefore has
constant curvature, and the perimeter
normalization gives the unit disk.
\end{proof}

\begin{proof}[Proof of Theorem~\ref{main}]
$1.$ Assume that $m_n=1$ for infinitely
many $n$; passing to a subsequence,
we can assume that $m_n=1$ for every $n$.
By Proposition~\ref{lem_regimi},
after passing to a further subsequence,
the essential curves $\mathscr C_n$
converge in the Hausdorff topology to
$\mathbb T\times\{\sigma_0\}$,
for some
$\sigma_0\in\left\{0,\frac{\pi}{2},\pi\right\}$,
and they are contained in strips of
vanishing width around this limiting circle. If $\sigma_0=\pi/2$,
Corollary \ref{cor:central-regime}
implies that $\Omega$ is a domain
of constant width.
If $\sigma_0\in\{0,\pi\}$,
Corollary \ref{cor:boundaries regime}
implies that $\Omega$ is the unit disk,
which, in particular, has constant width. \\
\indent $2.$ Assume that $m_n\neq1$ for infinitely
many $n$; passing to a subsequence,
we can assume that $m_n\neq1$ for every $n$.
By Proposition~\ref{lem_regimi},
after passing to a further subsequence,
the curves $\mathscr C_n$ converge to
$\mathbb T\times\{\sigma_0\}$,
and Corollary \ref{cor:mneq1} gives
$\sigma_0\in\{0,\pi\}$.
Then Corollary \ref{cor:boundaries regime}
implies that $\Omega$ is the unit disk.
\end{proof}

\noindent
To complete the paper, it remains to prove
Proposition \ref{prop:uniform}.
This is done in Section \ref{sec:proof-det},
on the basis of some local expansions for
short chords whose proofs, being rather
technical, are collected in Appendix
\ref{sec_technical}.

\section{Proof of Proposition \ref{prop:uniform}} \label{sec:proof-det}\label{prima tecnica}\label{sec:proof-uniform}

\noindent  We first expand the entries of the Hessian of the classical billiard generating function $h$ through order three in the angle $\theta$ of a short chord. The corresponding expansion of $\det(D^2h)$ starts at order four and is given through order five. Both expansions are uniform in the initial point, and their proofs are given in Appendix~\ref{sec_technical}.

\begin{proposition} \label{SVILUPPI hij}
Fix $x \in \R$, and let $X>x$ be sufficiently close to $x$. Let $\theta>0$ be the angle from $\gamma'(x)$ to the chord $\gamma(X) - \gamma(x)$ and $h(x,X) = - \Vert \gamma(X)- \gamma(x) \Vert$. Then, as $\theta \to 0^+$,
\begin{equation} \label{acca11}
h_{11}(x,X) = \frac{k}{2} \theta - \frac{k'}{3k}\theta^2 + 
\left(
\frac{2(k')^2}{9k^3}
-\frac{k''}{6k^2}
-\frac{k}{12}
\right)\theta^3 + O(\theta^4),   
\end{equation}
\begin{equation} \label{acca12}
h_{12}(x,X) = h_{21}(x,X) = -\frac{k}{2}\theta-\frac{2k'}{3k}\theta^2
+
\left(
\frac{4(k')^2}{9k^3}
-\frac{k''}{2k^2}
+\frac{k}{12}
\right)\theta^3
+O(\theta^4)
\end{equation}
and
\begin{equation} \label{acca22}
h_{22}(x,X) = \frac{k}{2} \theta + \frac{5k'}{3k}\theta^2 +
\left(
\frac{11k''}{6k^2}
-\frac{4(k')^2}{9k^3}
-\frac{k}{12}
\right)\theta^3
+O(\theta^4),
\end{equation}
where $k,k',k''$ are evaluated at $x$. Equivalently, in terms of the radius of curvature,
\begin{equation} \label{acca11RHO}
h_{11}(x,X) = \frac{1}{2\rho} \theta + \frac{\rho'}{3\rho}\theta^2 + \left(
\frac{\rho''}{6}
-\frac{(\rho')^2}{9\rho}
-\frac{1}{12\rho} \right)\theta^3 + O(\theta^4),   
\end{equation}
\begin{equation} \label{acca12RHO}
h_{12}(x,X) = h_{21}(x,X) 
= -\frac{1}{2\rho}\theta
+\frac{2\rho'}{3\rho}\theta^2
+
\left(
\frac{\rho''}{2}
-\frac{5(\rho')^2}{9\rho}
+\frac{1}{12\rho}
\right)\theta^3
+O(\theta^4),
\end{equation}
and
\begin{equation} \label{acca22RHO}
h_{22}(x,X) = \frac{1}{2\rho} \theta - \frac{5\rho'}{3\rho}\theta^2 +
\left(
-\frac{11\rho''}{6}
+\frac{29(\rho')^2}{9\rho}
-\frac{1}{12\rho}
\right)\theta^3
+O(\theta^4),
\end{equation}
where $\rho,\rho',\rho''$ are evaluated at $x$. Moreover, all the remainders above can be bounded uniformly with respect to the initial point $x$.
\end{proposition}

\noindent For a generic short chord, we shall also need the following expansion of $\det (D^2 h)$.

\begin{lemma}\label{lem:local-determinant}
Fix $x \in \R$, and let $X>x$ be sufficiently close to $x$. Let $\theta>0$ be the angle from $\gamma'(x)$ to the chord $\gamma(X) - \gamma(x)$ and $h(x,X) = - \Vert \gamma(X)- \gamma(x) \Vert$. Then, as $\theta \to 0^+$,
\begin{equation}\label{eq:local-determinant-angle}
\begin{aligned}
h_{11}(x,X)h_{22}(x,X)-(h_{12}(x,X))^2
={}&
-\frac{\rho''}{3\rho}\theta^4 +
\left(
\frac{7\rho'\rho''}{9\rho}
-\frac{\rho'''}{3}
\right)\theta^5
+O(\theta^6),
\end{aligned}
\end{equation}
where $\rho,\rho',\rho'',\rho'''$ are evaluated at $x$. Moreover, the remainder in \eqref{eq:local-determinant-angle}
can be bounded uniformly with respect to the initial point $x$.
\end{lemma}

\noindent We now apply these expansions to the two chords in Proposition~\ref{prop:uniform}. We work under the assumptions of Proposition \ref{prop:uniform}, we write $\ell=\ell_n$, and the symbols $O(\cdot)$ are understood according to the convention of Section \ref{sec:uniform}; in particular, all the implied constants depend only on $\Omega$. By Lemma \ref{lem:uniform-apriori}, we have $\theta=O(\ell)$, $\psi=\theta-\frac23\rho'_1\theta^2+O(\theta^3)$ and $\delta=X_2-x_1-m_n\pi=O(\ell)$. Moreover, the assumption $\rho'(x+\pi)=-\rho'(x)$ for every $x$, differentiated once and twice, gives
\begin{equation}\label{eq:antisym}
\rho'_\pi=-\rho'_1,\qquad \rho''_\pi=-\rho''_1,\qquad \rho'''_\pi=-\rho'''_1 .
\end{equation}
Since $m_n$ is odd, point $(ii)$ of Lemma \ref{lem:uniform-apriori} and formula \eqref{eq:antisym} give
\begin{equation}\label{eq:rho-X2-uniform}
\rho(X_2)=\rho_\pi-\rho'_1\delta+O(\ell^2),\qquad
\rho'(X_2)=-\rho'_1-\rho''_1\delta+O(\ell^2),\qquad
\rho''(X_2)=-\rho''_1-\rho'''_1\delta+O(\ell^2).
\end{equation}
\emph{A rescaled form of the determinant.} In formula \eqref{eq:alfabeta}, we defined the quantities $\alpha:=\sin^3\psi/\ell$ and $\beta:=\sin^3\theta/\ell$, which enter into the expression \eqref{formula determinante} of the determinant. We set
\begin{equation}\label{eq:rescaling}
\widetilde\Delta_j:=\frac{\Delta_j}{\theta^4},\qquad \widetilde K_j:=\frac{\ell K_j}{\theta^4}\quad(j=1,2),\qquad \widetilde{\mathcal C}:=\frac{\mathcal C}{\theta^4}.
\end{equation}
Multiplying \eqref{formula determinante} by $\ell^2/\theta^8$, and using $\ell^2\alpha\beta=\sin^3\psi\,\sin^3\theta$, we can write
\begin{equation}\label{eq:factorization}
\frac{\ell^2\det(DF_\ell)}{\theta^8}
=\ell^2\,\widetilde\Delta_1\widetilde\Delta_2-\ell\bigl(\widetilde K_1\widetilde\Delta_2+\widetilde K_2\widetilde\Delta_1\bigr)
+\theta^2\,\frac{\sin^3\psi\,\sin^3\theta}{\theta^6}\,\widetilde{\mathcal C}.
\end{equation}
{Lemmas~\ref{lem:first-chord} and~\ref{lem:second-chord} give the first-order expansions for the two chords. In the mixed term, the constant contributions cancel, leaving a term of order $\ell$ (Lemma~\ref{lem:mixed}). Lemma~\ref{lem:Ctilde} shows that $\widetilde{\mathcal C}=O(\ell)$, so the last term in \eqref{eq:factorization} contributes only at order $\ell^3$.}

\begin{lemma}[The first chord]\label{lem:first-chord}
One has
\begin{equation}\label{Delta1tilde}
\widetilde\Delta_1=-\frac{\rho''_1}{3\rho_1}+\left(\frac{7\rho'_1\rho''_1}{9\rho_1}-\frac{\rho'''_1}{3}\right)\theta+O(\ell^2)
\end{equation}
and
\begin{equation}\label{K1tilde}
\widetilde K_1=\frac{1}{\rho_1}-\frac{7\rho'_1}{3\rho_1}\,\theta+O(\ell^2).
\end{equation}
\end{lemma}

\begin{proof}
Formula \eqref{Delta1tilde} follows from \eqref{delta j}, \eqref{eq:rescaling} and Lemma \ref{lem:local-determinant}, applied at $x_1$ with angle $\theta$, since $O(\theta^2)=O(\ell^2)$ by point $(i)$ of Lemma \ref{lem:uniform-apriori}. By Proposition \ref{SVILUPPI hij}, $h^{(1)}_{11}=\frac{\theta}{2\rho_1}+\frac{\rho'_1}{3\rho_1}\theta^2+O(\theta^3)$ and $h^{(1)}_{22}=\frac{\theta}{2\rho_1}-\frac{5\rho'_1}{3\rho_1}\theta^2+O(\theta^3)$. Also, due to \eqref{eq:Lazutkin-combined}, we have $\sin^3\psi=\theta^3\bigl(1-2\rho'_1\theta+O(\theta^2)\bigr)$, while $\sin^3\theta=\theta^3+O(\theta^5)$. Hence
\[
\frac{\sin^3\psi\, h^{(1)}_{11}}{\theta^4}=\bigl(1-2\rho'_1\theta\bigr)\left(\frac{1}{2\rho_1}+\frac{\rho'_1}{3\rho_1}\theta\right)+O(\theta^2)=\frac{1}{2\rho_1}-\frac{2\rho'_1}{3\rho_1}\theta+O(\theta^2),
\qquad
\frac{\sin^3\theta\, h^{(1)}_{22}}{\theta^4}=\frac{1}{2\rho_1}-\frac{5\rho'_1}{3\rho_1}\theta+O(\theta^2).
\]
Plugging these expressions into \eqref{kappa j}, and taking \eqref{eq:rescaling} and point $(i)$ of Lemma \ref{lem:uniform-apriori} into account, we get
\[
\widetilde K_1=\frac{\sin^3\psi\, h^{(1)}_{11}+\sin^3\theta\, h^{(1)}_{22}}{\theta^4}=\frac{1}{\rho_1}-\frac{7\rho'_1}{3\rho_1}\theta+O(\ell^2),
\]
which is \eqref{K1tilde}.
\end{proof}

\begin{lemma}[The second chord]\label{lem:second-chord}
One has
\begin{equation}\label{delta 2 tilde}
\widetilde\Delta_2=\frac{\rho''_1}{3\rho_\pi}+\left(\frac{\rho'''_1}{3\rho_\pi}+\frac{\rho'_1\rho''_1}{3\rho_\pi^2}\right)\delta+\left(\frac{\rho'''_1}{3}-\frac{\rho'_1\rho''_1}{9\rho_\pi}\right)\theta+O(\ell^2)
\end{equation}
and
\begin{equation}\label{K2tilde}
\widetilde K_2=\frac{1}{\rho_\pi}+\frac{\rho'_1}{\rho_\pi^2}\,\delta-\frac{\rho'_1}{3\rho_\pi}\,\theta+O(\ell^2).
\end{equation}
\end{lemma}

\begin{proof}
\emph{Expansion of $\widetilde\Delta_2$.} We first observe that, due to formula \eqref{eq:Lazutkin-combined}, we have
\begin{equation}\label{psiovertheta}
(\psi/\theta)^4=1-\frac83\rho'_1\theta+O(\theta^2)
\end{equation}
Then, we apply Lemma \ref{lem:local-determinant} and Proposition \ref{SVILUPPI hij} at the initial point $X_2$, with angle $\psi$, and we use  \eqref{eq:rho-X2-uniform}. Since, by Lemma \ref{lem:uniform-apriori}, one has $\delta=O(\ell)$, for two of the terms appearing in the determinant in \eqref{eq:local-determinant-angle}, we can write
\begin{equation}\label{c4c5exp}
\begin{aligned}
-\frac{\rho''(X_2)}{3\rho(X_2)}=\frac{\rho''_1}{3\rho_\pi}+\left(\frac{\rho'''_1}{3\rho_\pi}+\frac{\rho'_1\rho''_1}{3\rho_\pi^2}\right)\delta+O(\ell^2)\\
\frac{7\rho'(X_2)\rho''(X_2)}{9\rho(X_2)}-\frac{\rho'''(X_2)}{3}=\frac{7\rho'_1\rho''_1}{9\rho_\pi}+\frac{\rho'''_1}{3}+O(\ell),
\end{aligned} 
\end{equation}
Now, by \eqref{delta j}, $\Delta_2$ is the determinant of the Hessian of $h$ along the second chord, which starts at $X_2$ with angle $\psi$. Hence Lemma \ref{lem:local-determinant}, applied at the initial point $X_2$ with angle $\psi$, gives
\[
\Delta_2=\Bigl[c_4(X_2)+c_5(X_2)\,\psi+O(\psi^2)\Bigr]\psi^4,
\]
where
 $c_4(X_2)$ and $c_5(X_2)$ are precisely the two quantities expanded in \eqref{c4c5exp}. We stress that this expansion is in powers of $\psi$, while $\widetilde\Delta_2$ is normalized by $\theta^4$ (see \eqref{eq:rescaling}). Therefore,
\begin{equation}\label{delta 2}
\widetilde\Delta_2=\frac{\Delta_2}{\theta^4}=\Bigl[c_4(X_2)+c_5(X_2)\,\psi+O(\psi^2)\Bigr]\Bigl(\frac{\psi}{\theta}\Bigr)^4 .
\end{equation}
We now expand both factors on the right hand side up to terms of order $O(\ell^2)$, recalling that $\theta=O(\ell)$, $\psi=O(\ell)$ and $\delta=O(\ell)$ by points $(i)$ and $(ii)$ of Lemma \ref{lem:uniform-apriori}. Due to \eqref{c4c5exp}, and since $\psi=\theta+O(\theta^2)$,
 the first factor on the right hand side of \eqref{delta 2} reads
\begin{equation}\label{firstfactor}
c_4(X_2)+c_5(X_2)\,\psi+O(\psi^2)=\frac{\rho''_1}{3\rho_\pi}+\left(\frac{\rho'''_1}{3\rho_\pi}+\frac{\rho'_1\rho''_1}{3\rho_\pi^2}\right)\delta+\left(\frac{7\rho'_1\rho''_1}{9\rho_\pi}+\frac{\rho'''_1}{3}\right)\theta+O(\ell^2).
\end{equation}
We now multiply this expression by $(\psi/\theta)^4$; taking \eqref{psiovertheta} into account and summing up, we obtain \eqref{delta 2 tilde}. Indeed, the products of the terms proportional to $\delta$ and $\theta$ in \eqref{firstfactor} with $-\frac83\rho'_1\theta+O(\theta^2)$ are $O(\ell^2)$, so that the only new contribution comes from the product of the term of order zero $\frac{\rho''_1}{3\rho_\pi}$ with $-\frac83\rho'_1\theta$; therefore, the coefficient of $\rho'_1\rho''_1\theta/\rho_\pi$ becomes $\frac79-\frac89=-\frac19$.\\
\emph{Expansion of $\widetilde K_2$.} Similarly, by Proposition \ref{SVILUPPI hij} and by the fact that $\psi=O(\theta)$ due to \eqref{eq:Lazutkin-combined}, we obtain  
$h^{(2)}_{11}=\frac{\psi}{2\rho(X_2)}+\frac{\rho'(X_2)}{3\rho(X_2)}\psi^2+O(\theta^3)$ and $h^{(2)}_{22}=\frac{\psi}{2\rho(X_2)}-\frac{5\rho'(X_2)}{3\rho(X_2)}\psi^2+O(\theta^3)$, so that, recalling \eqref{kappa j}, \eqref{eq:rescaling} and the definitions of $\alpha$ and $\beta$ in \eqref{eq:alfabeta}, we can write
\begin{equation}\label{K2tilde def}
\widetilde K_2=\frac{\ell K_2}{\theta^4}=\frac{\sin^3\psi\, h^{(2)}_{22}+\sin^3\theta\, h^{(2)}_{11}}{\theta^4}.
\end{equation}
Then, plugging the above expansions of $h^{(2)}_{11}$ and $h^{(2)}_{22}$ into the numerator of \eqref{K2tilde def}, we get
\begin{equation}\label{pezzi}
\sin^3\psi\, h^{(2)}_{22}=\frac{\psi^4}{2\rho(X_2)}-\frac{5\rho'(X_2)}{3\rho(X_2)}\psi^5+O(\theta^6),
\qquad
\sin^3\theta\, h^{(2)}_{11}=\frac{\theta^3\psi}{2\rho(X_2)}+\frac{\rho'(X_2)}{3\rho(X_2)}\theta^3\psi^2+O(\theta^6).
\end{equation}
We now divide by $\theta^4$. Due to \eqref{eq:Lazutkin-combined}, one has $\psi/\theta=1-\frac23\rho'_1\theta+O(\theta^2)$, so that, also taking \eqref{psiovertheta} into account, we have
\begin{equation}\label{espansioni}
\begin{aligned}
\frac{\psi^4}{\theta^4}=&1-\frac83\rho'_1\theta+O(\theta^2),
\qquad
\frac{\theta^3\psi}{\theta^4}=\frac{\psi}{\theta}=1-\frac23\rho'_1\theta+O(\theta^2)\\
\frac{\psi^5}{\theta^4}=&\theta\Bigl(\frac{\psi}{\theta}\Bigr)^5=\theta+O(\theta^2),
\qquad
\frac{\theta^3\psi^2}{\theta^4}=\theta\Bigl(\frac{\psi}{\theta}\Bigr)^2=\theta+O(\theta^2).
\end{aligned} 
\end{equation}
Therefore, due to \eqref{pezzi} and to \eqref{espansioni}, the expression in \eqref{K2tilde def} reads
\begin{equation}\label{K2tilde intermediate}
\widetilde K_2=\frac{1}{\rho(X_2)}\left(1-\frac53\rho'_1\theta\right)-\frac{4\rho'(X_2)}{3\rho(X_2)}\,\theta+O(\ell^2).
\end{equation}
Finally, by \eqref{eq:rho-X2-uniform}, we have $\rho(X_2)=\rho_\pi\bigl(1-\frac{\rho'_1}{\rho_\pi}\delta+O(\ell^2)\bigr)$, so that, substituting this expansion into \eqref{K2tilde intermediate}, we obtain
\[
\widetilde K_2=\frac{1}{\rho_\pi}+\frac{\rho'_1}{\rho_\pi^2}\,\delta-\Bigl(\frac53-\frac43\Bigr)\frac{\rho'_1}{\rho_\pi}\,\theta+O(\ell^2)
=\frac{1}{\rho_\pi}+\frac{\rho'_1}{\rho_\pi^2}\,\delta-\frac{\rho'_1}{3\rho_\pi}\,\theta+O(\ell^2),
\]
which is \eqref{K2tilde}.
\end{proof}

\begin{lemma}[The mixed term]\label{lem:mixed}
One has
\begin{equation}\label{mixed term}
\widetilde K_1\widetilde\Delta_2+\widetilde K_2\widetilde\Delta_1
=\frac{\rho'_1\rho'''_1}{9\rho_1\rho_\pi}\,\ell+O(\ell^2).
\end{equation}
\end{lemma}

\begin{proof}
We observe that each of the four quantities $\widetilde K_1$, $\widetilde\Delta_1$ (see Lemma \ref{lem:first-chord}), and $\widetilde K_2$, $\widetilde\Delta_2$ (see Lemma \ref{lem:second-chord}) is the sum of a term of order zero in $\ell$, of a term proportional to $\delta$, of a term proportional to $\theta$, and of a remainder of order $O(\ell^2)$. Namely, collecting the corresponding coefficients, we have
\begin{equation}\label{tabella coefficienti}
\begin{aligned}
\widetilde K_1&=\frac{1}{\rho_1}-\frac{7\rho'_1}{3\rho_1}\,\theta+O(\ell^2),
&\qquad
\widetilde\Delta_2&=\frac{\rho''_1}{3\rho_\pi}+\left(\frac{\rho'''_1}{3\rho_\pi}+\frac{\rho'_1\rho''_1}{3\rho_\pi^2}\right)\delta+\left(\frac{\rho'''_1}{3}-\frac{\rho'_1\rho''_1}{9\rho_\pi}\right)\theta+O(\ell^2),\\
\widetilde K_2&=\frac{1}{\rho_\pi}+\frac{\rho'_1}{\rho_\pi^2}\,\delta-\frac{\rho'_1}{3\rho_\pi}\,\theta+O(\ell^2),
&\qquad
\widetilde\Delta_1&=-\frac{\rho''_1}{3\rho_1}+\left(\frac{7\rho'_1\rho''_1}{9\rho_1}-\frac{\rho'''_1}{3}\right)\theta+O(\ell^2).
\end{aligned}
\end{equation}
Since $\delta=O(\ell)$ and $\theta=O(\ell)$ by points $(i)$ and $(ii)$ of Lemma \ref{lem:uniform-apriori}, the product of two quantities of the form $A=a_0+a_\delta\delta+a_\theta\theta+O(\ell^2)$ and $B=b_0+b_\delta\delta+b_\theta\theta+O(\ell^2)$, with bounded coefficients, is given by
\begin{equation}\label{regola prodotto}
AB=a_0b_0+\bigl(a_0b_\delta+a_\delta b_0\bigr)\,\delta+\bigl(a_0b_\theta+a_\theta b_0\bigr)\,\theta+O(\ell^2),
\end{equation}
since all the other products are of order $O(\ell^2)$. We now apply \eqref{regola prodotto} to the products $\widetilde K_1\widetilde\Delta_2$ and $\widetilde K_2\widetilde\Delta_1$, and we sum the results, treating separately the terms of order zero, the terms proportional to $\delta$ and the terms proportional to $\theta$.\\
\emph{Terms of order zero.} They are given by
\[
\frac{1}{\rho_1}\cdot\frac{\rho''_1}{3\rho_\pi}+\frac{1}{\rho_\pi}\cdot\left(-\frac{\rho''_1}{3\rho_1}\right)=\frac{\rho''_1}{3\rho_1\rho_\pi}-\frac{\rho''_1}{3\rho_1\rho_\pi}=0 .
\]
We stress that this cancellation is a consequence of the identity $\rho''_\pi=-\rho''_1$ in \eqref{eq:antisym}.\\
\emph{Terms proportional to $\delta$.} Since $\widetilde K_1$ and $\widetilde\Delta_1$ do not contain any term proportional to $\delta$, these terms come from the product of the term of order zero of $\widetilde K_1$ with the coefficient of $\delta$ in $\widetilde\Delta_2$, and from the product of the coefficient of $\delta$ in $\widetilde K_2$ with the term of order zero of $\widetilde\Delta_1$. Their sum is
\[
\left[\frac{1}{\rho_1}\left(\frac{\rho'''_1}{3\rho_\pi}+\frac{\rho'_1\rho''_1}{3\rho_\pi^2}\right)+\frac{\rho'_1}{\rho_\pi^2}\left(-\frac{\rho''_1}{3\rho_1}\right)\right]\delta
=\left[\frac{\rho'''_1}{3\rho_1\rho_\pi}+\frac{\rho'_1\rho''_1}{3\rho_1\rho_\pi^2}-\frac{\rho'_1\rho''_1}{3\rho_1\rho_\pi^2}\right]\delta
=\frac{\rho'''_1}{3\rho_1\rho_\pi}\,\delta .
\]
\emph{Terms proportional to $\theta$.} By \eqref{regola prodotto}, there are four contributions, namely
\[
\begin{aligned}
\frac{1}{\rho_1}\left(\frac{\rho'''_1}{3}-\frac{\rho'_1\rho''_1}{9\rho_\pi}\right)&=\frac{\rho'''_1}{3\rho_1}-\frac{\rho'_1\rho''_1}{9\rho_1\rho_\pi}
&&\text{(order zero of }\widetilde K_1\text{ times coefficient of }\theta\text{ in }\widetilde\Delta_2),\\
-\frac{7\rho'_1}{3\rho_1}\cdot\frac{\rho''_1}{3\rho_\pi}&=-\frac{7\rho'_1\rho''_1}{9\rho_1\rho_\pi}
&&\text{(coefficient of }\theta\text{ in }\widetilde K_1\text{ times order zero of }\widetilde\Delta_2),\\
\frac{1}{\rho_\pi}\left(\frac{7\rho'_1\rho''_1}{9\rho_1}-\frac{\rho'''_1}{3}\right)&=\frac{7\rho'_1\rho''_1}{9\rho_1\rho_\pi}-\frac{\rho'''_1}{3\rho_\pi}
&&\text{(order zero of }\widetilde K_2\text{ times coefficient of }\theta\text{ in }\widetilde\Delta_1),\\
-\frac{\rho'_1}{3\rho_\pi}\cdot\left(-\frac{\rho''_1}{3\rho_1}\right)&=\frac{\rho'_1\rho''_1}{9\rho_1\rho_\pi}
&&\text{(coefficient of }\theta\text{ in }\widetilde K_2\text{ times order zero of }\widetilde\Delta_1).
\end{aligned}
\]
In the sum of these four contributions, the terms containing $\rho'_1\rho''_1$ cancel out, since their coefficients are $\frac{1}{9\rho_1\rho_\pi}(-1-7+7+1)=0$, while the terms containing $\rho'''_1$ give
\[
\left(\frac{\rho'''_1}{3\rho_1}-\frac{\rho'''_1}{3\rho_\pi}\right)\theta=\frac{\rho'''_1\,(\rho_\pi-\rho_1)}{3\rho_1\rho_\pi}\,\theta=-\frac{\rho'''_1\,(\rho_1-\rho_\pi)}{3\rho_1\rho_\pi}\,\theta .
\]
\emph{Conclusion.} Summing up the terms of order zero, the terms proportional to $\delta$ and the terms proportional to $\theta$, we obtain
\begin{equation}\label{mixed term 1}
\widetilde K_1\widetilde\Delta_2+\widetilde K_2\widetilde\Delta_1
=\frac{\rho'''_1}{3\rho_1\rho_\pi}\,\delta-\frac{\rho'''_1\,(\rho_1-\rho_\pi)}{3\rho_1\rho_\pi}\,\theta+O(\ell^2)
=\frac{\rho'''_1}{3\rho_1\rho_\pi}\Bigl(\delta-(\rho_1-\rho_\pi)\theta\Bigr)+O(\ell^2).
\end{equation}
Finally, by point $(ii)$ of Lemma \ref{lem:uniform-apriori}, we have $\delta-(\rho_1-\rho_\pi)\theta=\frac{\rho'_1}{3}\ell+O(\ell^2)$. Plugging this into \eqref{mixed term 1}, and since $\frac{\rho'''_1}{3\rho_1\rho_\pi}$ is bounded, we conclude that
\[
\widetilde K_1\widetilde\Delta_2+\widetilde K_2\widetilde\Delta_1
=\frac{\rho'''_1}{3\rho_1\rho_\pi}\cdot\frac{\rho'_1}{3}\,\ell+O(\ell^2)
=\frac{\rho'_1\rho'''_1}{9\rho_1\rho_\pi}\,\ell+O(\ell^2),
\]
which is \eqref{mixed term}.
\end{proof}

\begin{lemma}[The term $\widetilde{\mathcal C}$]\label{lem:Ctilde}
One has
\begin{equation}\label{eq:Ctilde-general}
\widetilde{\mathcal C}=\frac{1}{\rho_1\rho(X_2)}\left[\bigl(\rho'_1+\rho'(X_2)\bigr)^2-\frac{\bigl(\rho_1+\rho(X_2)\bigr)\bigl(\rho''_1+\rho''(X_2)\bigr)}{3}\right]+O(\ell).
\end{equation}
In particular, $\widetilde{\mathcal C}=O(\ell)$.
\end{lemma}

\begin{proof}
By \eqref{c} and \eqref{eq:rescaling}, we have
\begin{equation}\label{eq:C-H}
\theta^4\,\widetilde{\mathcal C}=\Delta_1+\Delta_2+H,
\qquad\text{where}\qquad
H:=h^{(1)}_{11}h^{(2)}_{11}+h^{(1)}_{22}h^{(2)}_{22}-2h^{(1)}_{12}h^{(2)}_{12}.
\end{equation}
We first expand $H$. By Proposition \ref{SVILUPPI hij}, applied at $x_1$ with angle $\theta$ and at $X_2$ with angle $\psi$, we can write
\begin{equation}\label{eq:hij-coeff}
h^{(1)}_{ij}=\sum_{k=1}^3A_{ij,k}\,\theta^k+O(\theta^4),\qquad
h^{(2)}_{ij}=\sum_{k=1}^3A'_{ij,k}\,\psi^k+O(\psi^4),
\end{equation}
where the coefficients $A_{ij,k}$ are those appearing in \eqref{acca11RHO}, \eqref{acca12RHO} and \eqref{acca22RHO}, with $\rho,\rho',\rho''$ evaluated at $x_1$, while the coefficients $A'_{ij,k}$ are the same quantities, with $\rho,\rho',\rho''$ evaluated at $X_2$. In particular,
\begin{equation}\label{eq:coeff-12}
A_{11,1}=A_{22,1}=-A_{12,1}=\frac{1}{2\rho_1},\qquad
A_{11,2}=\frac{\rho'_1}{3\rho_1},\qquad
A_{12,2}=\frac{2\rho'_1}{3\rho_1},\qquad
A_{22,2}=-\frac{5\rho'_1}{3\rho_1},
\end{equation}
and analogously for the $A'_{ij,k}$, with $\rho_1,\rho'_1$ replaced by $\rho(X_2),\rho'(X_2)$. Since each of the functions $h^{(1)}_{ij}$, $h^{(2)}_{ij}$ is $O(\theta)$ and $\psi=O(\theta)$ by \eqref{eq:Lazutkin-combined}, plugging \eqref{eq:hij-coeff} into the definition of $H$ in \eqref{eq:C-H} gives
\begin{equation}\label{eq:H-expansion}
H=\sum_{k,l=1}^{3}P_{kl}\,\theta^k\psi^l+O(\theta^5),
\qquad
P_{kl}:=A_{11,k}A'_{11,l}+A_{22,k}A'_{22,l}-2A_{12,k}A'_{12,l}.
\end{equation}
Set $S_k:=A_{11,k}+A_{22,k}+2A_{12,k}$ and $S'_k:=A'_{11,k}+A'_{22,k}+2A'_{12,k}$, for $k=1,2,3$. By the first identity in \eqref{eq:coeff-12}, for $k=1$ we have
\begin{equation}\label{eq:P1l}
P_{1l}=\frac{1}{2\rho_1}\bigl(A'_{11,l}+A'_{22,l}+2A'_{12,l}\bigr)=\frac{S'_l}{2\rho_1},
\qquad\text{and, analogously,}\qquad
P_{k1}=\frac{S_k}{2\rho(X_2)} .
\end{equation}
Moreover, by \eqref{eq:coeff-12}, $S_1=\frac{1}{2\rho_1}(1+1-2)=0$ and $S_2=\frac{\rho'_1}{3\rho_1}(1-5+4)=0$, and the same holds for $S'_1$ and $S'_2$; while, collecting the coefficients of $\theta^3$ in \eqref{acca11RHO}, \eqref{acca12RHO} and \eqref{acca22RHO},
\begin{equation}\label{eq:S3}
S_3=\rho''_1\Bigl(\frac16-\frac{11}{6}+1\Bigr)+\frac{(\rho'_1)^2}{\rho_1}\Bigl(-\frac19+\frac{29}{9}-\frac{10}{9}\Bigr)+\frac{1}{\rho_1}\Bigl(-\frac1{12}-\frac1{12}+\frac{2}{12}\Bigr)
=-\frac{2\rho''_1}{3}+\frac{2(\rho'_1)^2}{\rho_1},
\end{equation}
and analogously $S'_3=-\frac{2\rho''(X_2)}{3}+\frac{2\rho'(X_2)^2}{\rho(X_2)}$. Consequently, by \eqref{eq:P1l}, $P_{11}=0$ and $P_{12}=P_{21}=0$: all the terms of order two and three in \eqref{eq:H-expansion} vanish identically. As for the terms of order four, which correspond to $(k,l)\in\{(1,3),(3,1),(2,2)\}$, by \eqref{eq:P1l}, \eqref{eq:S3} and \eqref{eq:coeff-12} we have
\[
\begin{aligned}
P_{13}&=\frac{S'_3}{2\rho_1}=-\frac{\rho''(X_2)}{3\rho_1}+\frac{\rho'(X_2)^2}{\rho_1\rho(X_2)},
\qquad
P_{31}=\frac{S_3}{2\rho(X_2)}=-\frac{\rho''_1}{3\rho(X_2)}+\frac{(\rho'_1)^2}{\rho_1\rho(X_2)},\\
P_{22}&=\frac{\rho'_1\rho'(X_2)}{9\rho_1\rho(X_2)}\bigl(1\cdot1+(-5)\cdot(-5)-2\cdot2\cdot2\bigr)=\frac{2\rho'_1\rho'(X_2)}{\rho_1\rho(X_2)}.
\end{aligned}
\]
Since $\psi/\theta=1+O(\theta)$ by \eqref{eq:Lazutkin-combined}, we have $\theta\psi^3$, $\theta^3\psi$, $\theta^2\psi^2=\theta^4\bigl(1+O(\theta)\bigr)$. Therefore, dividing \eqref{eq:H-expansion} by $\theta^4$, and summing up the three terms of order four, we obtain
\begin{equation}\label{eq:H-final}
\frac{H}{\theta^4}=P_{13}+P_{31}+P_{22}+O(\theta)
=-\frac{\rho''(X_2)}{3\rho_1}-\frac{\rho''_1}{3\rho(X_2)}+\frac{\bigl(\rho'_1+\rho'(X_2)\bigr)^2}{\rho_1\rho(X_2)}+O(\theta).
\end{equation}
On the other hand, by \eqref{delta j} and by Lemma \ref{lem:local-determinant}, applied at $x_1$ with angle $\theta$ and at $X_2$ with angle $\psi$, and since $\psi/\theta=1+O(\theta)$, we have
\begin{equation}\label{eq:Delta-leading}
\frac{\Delta_1}{\theta^4}=-\frac{\rho''_1}{3\rho_1}+O(\theta),
\qquad
\frac{\Delta_2}{\theta^4}=-\frac{\rho''(X_2)}{3\rho(X_2)}+O(\theta).
\end{equation}
We now sum \eqref{eq:H-final} and \eqref{eq:Delta-leading}, according to \eqref{eq:C-H}. The four terms containing the second derivatives of $\rho$ combine as
\[
-\frac{\rho''(X_2)}{3\rho_1}-\frac{\rho''_1}{3\rho(X_2)}-\frac{\rho''_1}{3\rho_1}-\frac{\rho''(X_2)}{3\rho(X_2)}
=-\frac13\bigl(\rho''_1+\rho''(X_2)\bigr)\left(\frac{1}{\rho_1}+\frac{1}{\rho(X_2)}\right)
=-\frac{\bigl(\rho_1+\rho(X_2)\bigr)\bigl(\rho''_1+\rho''(X_2)\bigr)}{3\rho_1\rho(X_2)},
\]
which gives \eqref{eq:Ctilde-general}, since $O(\theta)=O(\ell)$ by point $(i)$ of Lemma \ref{lem:uniform-apriori}. Finally, by \eqref{eq:rho-X2-uniform} and since $\delta=O(\ell)$,
\[
\rho'_1+\rho'(X_2)=-\rho''_1\delta+O(\ell^2)=O(\ell),
\qquad
\rho''_1+\rho''(X_2)=-\rho'''_1\delta+O(\ell^2)=O(\ell).
\]
Hence, the term in square brackets in \eqref{eq:Ctilde-general} is $O(\ell^2)+O(\ell)=O(\ell)$, while the prefactor $1/(\rho_1\rho(X_2))$ is bounded, since $\rho$ is bounded away from zero. This proves that $\widetilde{\mathcal C}=O(\ell)$.
\end{proof}

\begin{proof}[Proof of Proposition \ref{prop:uniform}]
We estimate the three terms on the right hand side of \eqref{eq:factorization}. First, by \eqref{Delta1tilde} and \eqref{delta 2 tilde}, $\widetilde\Delta_1$ and $\widetilde\Delta_2$ coincide with their terms of order zero, up to $O(\ell)$; hence
\[
\ell^2\,\widetilde\Delta_1\widetilde\Delta_2=\ell^2\left(-\frac{\rho''_1}{3\rho_1}\right)\frac{\rho''_1}{3\rho_\pi}+O(\ell^3)=-\frac{(\rho''_1)^2}{9\rho_1\rho_\pi}\,\ell^2+O(\ell^3).
\]
Second, by Lemma \ref{lem:mixed},
\[
-\ell\bigl(\widetilde K_1\widetilde\Delta_2+\widetilde K_2\widetilde\Delta_1\bigr)=-\frac{\rho'_1\rho'''_1}{9\rho_1\rho_\pi}\,\ell^2+O(\ell^3).
\]
Third, since $0<\sin t\leq t$ for $t\in(0,\pi/2)$, and since $\psi\leq2\theta$ for $n$ large by \eqref{eq:Lazutkin-combined}, we have $0<\frac{\sin^3\psi\,\sin^3\theta}{\theta^6}\leq\frac{\psi^3}{\theta^3}\leq8$. Together with $\theta=O(\ell)$ and with Lemma \ref{lem:Ctilde}, this shows that the last term in \eqref{eq:factorization} is $O(\ell^2)\cdot O(\ell)=O(\ell^3)$. Summing up, \eqref{eq:factorization} gives
\[
\frac{\ell^2\det(DF_\ell)}{\theta^8}=-\frac{\rho'_1\rho'''_1+(\rho''_1)^2}{9\rho_1\rho_\pi}\,\ell^2+O(\ell^3),
\]
and dividing by $\ell^2$ we obtain \eqref{eq:det-uniform}.
\end{proof}

\begin{appendices}

\section{Expansions associated with a short chord} \label{sec_technical}

This appendix is devoted to proving the local expansions associated with a short chord (as $\theta \to 0^+$) stated in Section \ref{prima tecnica}, namely Proposition \ref{SVILUPPI hij} and Lemma \ref{lem:local-determinant}.

\subsection{Proof of Proposition \ref{SVILUPPI hij}} \label{sec:proof-svil-hij}

\noindent The detailed proof of this proposition is a direct consequence of Lemmas \ref{primo lemma}, \ref{secondo lemma} and \ref{terzo lemma} here below.

\begin{lemma} \label{primo lemma}
Fix $x \in \R$, and let $X>x$ be sufficiently close to $x$. Let $\theta>0$ be the angle from $\gamma'(x)$ to the chord $\gamma(X) - \gamma(x)$ and $h(x,X) = - \Vert \gamma(X)- \gamma(x) \Vert$. 
\begin{itemize}
\item[$(a)$] As $\theta\to0^+$,
\[
\begin{aligned}
h(x,X) =
- \frac{2}{k}\theta
+ \frac{4k'}{3k^3}\theta^2
-
\left(
\frac{16(k')^2}{9k^5}
-\frac{2k''}{3k^4}
-\frac{1}{3k}
\right)\theta^3
+O(\theta^4),
\end{aligned}
\]
where $k,k',k''$ are evaluated at $x$. Equivalently, in terms of the radius of curvature,
\[
\begin{aligned}
h(x,X)
= - 2\rho\theta
- \frac{4}{3}\rho\rho'\theta^2
-
\left(
\frac{2}{3}\rho^2\rho''
+\frac{4}{9}\rho(\rho')^2
-\frac{\rho}{3}
\right)\theta^3
+O(\theta^4),
\end{aligned}
\]
where $\rho,\rho',\rho''$ are evaluated at $x$.
\item[$(b)$] As $\theta\to 0^+$,
\[
\begin{aligned}
\frac{1}{h(x,X)}
=
-\frac{k}{2\theta}
-\frac{k'}{3k}
+
\left(
\frac{2(k')^2}{9k^3}
-\frac{k''}{6k^2}
-\frac{k}{12}
\right)\theta
+O(\theta^2),
\end{aligned}
\]
where $k, k', k''$ are evaluated at $x$. Equivalently, in terms of the radius of curvature,
\[
\frac{1}{h(x,X)}
=
-\frac{1}{2\rho\theta}
+\frac{\rho'}{3\rho}
+
\left(
\frac{\rho''}{6}
-\frac{(\rho')^2}{9\rho}
-\frac{1}{12\rho}
\right)\theta
+O(\theta^2),
\]
where $\rho$, $\rho'$, and $\rho''$ are evaluated at $x$.
\end{itemize}

\end{lemma}

\begin{proof} $(a)$ Let $T$ and $N$ be the positively oriented tangent and inward unit
normal, respectively. From Frenet formulas we have $T'=kN$ and $N'=-kT$. Hence, successive differentiation of $\gamma'=T$ gives
\begin{equation} \label{frenet}
\begin{cases}
\gamma''=kN \\ 
\gamma'''=-k^2T+k'N \\
\gamma''''=-3kk'T+(k''-k^3)N
\end{cases}
\end{equation}
Set $\eta = X-x$. From Taylor expansion of $\gamma$ at $x$, we then obtain
\[
\begin{aligned}
\gamma(x+\eta)-\gamma(x)
= \underbrace{\left(
\eta-\frac{k^2}{6}\eta^3-\frac{kk'}{8}\eta^4
+O(\eta^5)
\right)}_{:=A(\eta)}T +
\underbrace{\left(
\frac{k}{2}\eta^2+\frac{k'}{6}\eta^3
+\frac{k''-k^3}{24}\eta^4
+O(\eta^5)
\right)}_{:=B(\eta)}N.
\end{aligned}
\]
By the definition of $\theta$,
\[
\tan\theta=\frac{B(\eta)}{A(\eta)} =
\frac{k}{2}\eta +\frac{k'}{6} \eta^2
+\frac{k''+k^3}{24}\eta^3+O(\eta^4).
\]
In order to invert this relation, we write $\eta = c_1\theta+c_2\theta^2+c_3\theta^3+O(\theta^4)$ and use $\tan\theta=\theta+\frac{\theta^3}{3}+O(\theta^5)$. Comparing coefficients of equal powers of $\theta$, we find
\[
c_1=\frac{2}{k},
\qquad
c_2=-\frac{4k'}{3k^3}, \qquad c_3=
\frac{16(k')^2}{9k^5}
-\frac{2k''}{3k^4}.
\]
Therefore,
\begin{equation} \label{eta in funzione di theta}
\eta 
=
\frac{2}{k}\theta
-\frac{4k'}{3k^3}\theta^2
+
\left(
\frac{16(k')^2}{9k^5}
-\frac{2k''}{3k^4}
\right)\theta^3
+O(\theta^4).
\end{equation}
Recall now that $\Vert \gamma(x + \eta) -\gamma(x) \Vert = \frac{A(\eta)}{\cos\theta}$. By using then the expansion for $A(\eta)$ and $\frac{1}{\cos\theta}
= 1+\frac{\theta^2}{2}+O(\theta^4)$, we obtain
\[
\Vert \gamma(x + \eta) -\gamma(x) \Vert
=
\eta - \frac{k^2}{6} \eta^3+\frac{\eta\theta^2}{2}
+O(\theta^4).
\]
So that, by expansion (\ref{eta in funzione di theta}), we have
\[
\begin{aligned}
\Vert \gamma(x + \eta) -\gamma(x) \Vert
= \frac{2}{k}\theta
-\frac{4k'}{3k^3}\theta^2 + \left(
\frac{16(k')^2}{9k^5}
-\frac{2k''}{3k^4}
-\frac{1}{3k}
\right)\theta^3
+O(\theta^4).
\end{aligned}
\]
To rewrite the formula in terms of the radius of curvature, use
\[
k = \frac{1}{\rho},
\qquad
k'=-\frac{\rho'}{\rho^2},
\qquad
k''=
\frac{2(\rho')^2}{\rho^3}
-\frac{\rho''}{\rho^2}.
\]
The linear and quadratic coefficients become
\[
\frac{2}{k}=2\rho,
\qquad
-\frac{4k'}{3k^3}
=
\frac{4}{3}\rho\rho'.
\]
For the cubic coefficient, we have
\[
\begin{aligned}
\frac{16(k')^2}{9k^5}
-\frac{2k''}{3k^4}
-\frac{1}{3k}
&=
\frac{16}{9}\rho(\rho')^2
-\frac{2}{3}
\left(
2\rho(\rho')^2-\rho^2\rho''
\right)
-\frac{\rho}{3}\\
&=
\frac{2}{3}\rho^2\rho''
+\frac{4}{9}\rho(\rho')^2
-\frac{\rho}{3}.
\end{aligned}
\]
This proves the equivalent expansion
\[
\begin{aligned}
\Vert \gamma(x + \eta) -\gamma(x) \Vert
=
2\rho\theta
+\frac{4}{3}\rho\rho'\theta^2 
+
\left(
\frac{2}{3}\rho^2\rho''
+\frac{4}{9}\rho(\rho')^2
-\frac{\rho}{3}
\right)\theta^3
+O(\theta^4).
\end{aligned}
\]
$(b)$ Factoring out the leading term of the expansion of $h(x,X)$, we obtain
\[
h(x,X)
=
-\frac{2}{k}\theta
\left[
1-\frac{2k'}{3k^2}\theta
+
\left(
\frac{8(k')^2}{9k^4}
-\frac{k''}{3k^3}
-\frac{1}{6}
\right)\theta^2
+O(\theta^3)
\right].
\]
We use the elementary identity
\[
\frac{1}{1+a\theta+b\theta^2+O(\theta^3)}
=
1-a\theta+(a^2-b)\theta^2+O(\theta^3).
\]
In our case, 
\[
a=-\frac{2k'}{3k^2} \qquad \text{and}
 \qquad
b=
\frac{8(k')^2}{9k^4}
-\frac{k''}{3k^3}
-\frac{1}{6}.
\]
So that
\[
\begin{aligned}
a^2-b
=
\frac{4(k')^2}{9k^4}
-\left(
\frac{8(k')^2}{9k^4}
-\frac{k''}{3k^3}
-\frac{1}{6}
\right)
=
-\frac{4(k')^2}{9k^4}
+\frac{k''}{3k^3}
+\frac{1}{6}.
\end{aligned}
\]
It then follows that
\[
\begin{aligned}
\frac{1}{h(x,X)}
={}&
-\frac{k}{2\theta}
\left[
1+\frac{2k'}{3k^2}\theta
+
\left(
-\frac{4(k')^2}{9k^4}
+\frac{k''}{3k^3}
+\frac{1}{6}
\right)\theta^2
+O(\theta^3)
\right]\\
={}&
-\frac{k}{2\theta}
-\frac{k'}{3k} +
\left(
\frac{2(k')^2}{9k^3}
-\frac{k''}{6k^2}
-\frac{k}{12}
\right)\theta
+O(\theta^2).
\end{aligned}
\]
In terms of the radius of curvature
\[
\frac{1}{h(x,X)}
=
-\frac{1}{2\rho\theta}
+\frac{\rho'}{3\rho}
+
\left(
\frac{\rho''}{6}
-\frac{(\rho')^2}{9\rho}
-\frac{1}{12\rho}
\right)\theta
+O(\theta^2).
\]
\end{proof}

\begin{lemma} \label{secondo lemma}
Fix $x \in \R$, and let $X>x$ be sufficiently close to $x$. Let $\theta>0$ be the angle from $\gamma'(x)$ to the chord $\gamma(X) - \gamma(x)$ and $\psi > 0$ be the angle from $-\gamma'(X)$ to the (reversed) chord $\gamma(x) - \gamma(X)$. Then, as $\theta \to 0^+$,
\[
\sin\psi
=
\theta+\frac{2k'}{3k^2}\theta^2
+
\left(
\frac{2k''}{3k^3}
-\frac{8(k')^2}{9k^4}
-\frac{1}{6}
\right)\theta^3
+O(\theta^4),
\]
where $k, k', k''$ are evaluated at $x$. 
\end{lemma}

\begin{proof}
We use the Lazutkin expansion of the angle at the second endpoint of
a short chord:
\[
\psi
=
\theta-\frac{2}{3}\rho'\theta^2
+
\left(
\frac{4}{9}(\rho')^2
-\frac{2}{3}\rho\rho''
\right)\theta^3
+O(\theta^4),
\]
where the derivatives of $\rho$ are taken with respect to arc length
and evaluated at $x$ (see \cite{Lazutkin_1973}). 
Using the Taylor expansion of $\sin \psi$ and substituting the Lazutkin expansion of $\psi$, we obtain
\[
\sin\psi
=
\theta-\frac{2}{3}\rho'\theta^2
+
\left(
\frac{4}{9}(\rho')^2
-\frac{2}{3}\rho\rho''
-\frac{1}{6}
\right)\theta^3
+O(\theta^4).
\]
Expressing the result in terms of the curvature, we have
\[
\sin\psi
=
\theta+\frac{2k'}{3k^2}\theta^2
+
\left(
\frac{2k''}{3k^3}
-\frac{8(k')^2}{9k^4}
-\frac{1}{6}
\right)\theta^3
+O(\theta^4),
\]
as desired. 
\end{proof}

\begin{lemma} \label{terzo lemma}
Fix $x \in \R$, and let $X>x$ be sufficiently close to $x$. Let $\theta>0$ be the angle from $\gamma'(x)$ to the chord $\gamma(X) - \gamma(x)$. Then, as $\theta \to 0^+$,
\[
k(X)
= k
+\frac{2k'}{k}\theta
+
\left(
\frac{2k''}{k^2}
-\frac{4k'^2}{3k^3}
\right)\theta^2
+O(\theta^3),
\]
where $k, k', k''$ are evaluated at $x$. 
\end{lemma}
\begin{proof}
Set $\eta=X-x$. Taylor's formula for the curvature at $x$ gives
\[
k(X)
=
k(x+\eta)
=
k +k'\eta
+\frac{1}{2}k''\eta^2
+O(\eta^3).
\]
From formula (\ref{eta in funzione di theta}), we know that
\[
\eta
=
\frac{2}{k}\theta
-\frac{4k'}{3k^3}\theta^2
+O(\theta^3).
\]
Consequently
\[
k'\eta
= \frac{2k'}{k}\theta
-\frac{4k'^2}{3k^3}\theta^2
+O(\theta^3) \qquad 
\text{and} \qquad \frac{1}{2}k''\eta^2
=
\frac{2k''}{k^2}\theta^2
+O(\theta^3).
\]
Substituting these last two expressions into the Taylor expansion of $k(X)$,
we obtain 
\[
k(X)
=
k
+\frac{2k'}{k}\theta
+
\left(
\frac{2k''}{k^2}
-\frac{4k'^2}{3k^3}
\right)\theta^2
+O(\theta^3),
\]
as claimed.
\end{proof}
\noindent We are now ready to give the proof of Proposition \ref{SVILUPPI hij}. 
\begin{proof}[Proof of Proposition~\ref{SVILUPPI hij}]
Formulas (2.1) in \cite[p.~149]{Bialy_1993} give
$$\begin{cases}
h_{11}(x,X) = \frac{\sin^2\theta}{h(x,X)} + k\sin \theta \\
h_{12}(x,X) = \frac{\sin\theta \sin \psi}{h(x,X)} \\
h_{22}(x,X) = \frac{\sin^2\psi}{h(x,X)} + k(X) \sin \psi 
\end{cases}
$$
The expansion of $h_{11}(x,X)$ as $\theta \to 0^+$ is then a consequence of Lemma \ref{primo lemma}:
$$
\begin{aligned}
h_{11}(x,X) &= \left( \theta - \frac{\theta^3}{3!} + \frac{\theta^5}{5!} + O(\theta^7)\right)^2 \left( -\frac{k}{2\theta}
-\frac{k'}{3k} + 
\left(
\frac{2(k')^2}{9k^3}
-\frac{k''}{6k^2}
-\frac{k}{12}
\right)\theta
+O(\theta^2) \right) \\
&+ k \left( \theta - \frac{\theta^3}{3!} + \frac{\theta^5}{5!} + O(\theta^7) \right) \\
&= \frac{k}{2} \theta - \frac{k'}{3k}\theta^2 +
\left(
\frac{2(k')^2}{9k^3}
-\frac{k''}{6k^2}
-\frac{k}{12}
\right)\theta^3 + O(\theta^4),
\end{aligned}$$
which gives (\ref{acca11}). \\
Similarly, the expansion of $h_{12}(x,X)$ as $\theta \to 0^+$ comes from Lemmas \ref{primo lemma} and \ref{secondo lemma}:
$$
\begin{aligned}
h_{12}(x,X) &= \left( \theta - \frac{\theta^3}{3!} + \frac{\theta^5}{5!} + O(\theta^7)\right) \left( \theta+\frac{2k'}{3k^2}\theta^2
+
\left(
\frac{2k''}{3k^3}
-\frac{8(k')^2}{9k^4}
-\frac{1}{6}
\right)\theta^3
+O(\theta^4) \right) \\
& \cdot \left( -\frac{k}{2\theta}
-\frac{k'}{3k} + 
\left(
\frac{2(k')^2}{9k^3}
-\frac{k''}{6k^2}
-\frac{k}{12}
\right)\theta
+O(\theta^2) \right) \\
&= -\frac{k}{2}\theta-\frac{2k'}{3k}\theta^2
+
\left(
\frac{4(k')^2}{9k^3}
-\frac{k''}{2k^2}
+\frac{k}{12}
\right)\theta^3
+O(\theta^4),
\end{aligned}$$
which gives (\ref{acca12}). \\
Finally, for the expansion of $h_{22}(x,X)$ as $\theta \to 0^+$, we need to use all the Lemmas \ref{primo lemma}, \ref{secondo lemma} and \ref{terzo lemma}:
$$
\begin{aligned}
h_{22}(x,X) &= \left( \theta+\frac{2k'}{3k^2}\theta^2
+
\left(
\frac{2k''}{3k^3}
-\frac{8(k')^2}{9k^4}
-\frac{1}{6}
\right)\theta^3
+O(\theta^4) \right)^2 \\
&\cdot \left( -\frac{k}{2\theta}
-\frac{k'}{3k} + 
\left(
\frac{2(k')^2}{9k^3}
-\frac{k''}{6k^2}
-\frac{k}{12}
\right)\theta
+O(\theta^2) \right) \\
&+ \left( k
+\frac{2k'}{k}\theta
+
\left(
\frac{2k''}{k^2}
-\frac{4k'^2}{3k^3}
\right)\theta^2
+O(\theta^3)
\right) \left( \theta+\frac{2k'}{3k^2}\theta^2
+
\left(
\frac{2k''}{3k^3}
-\frac{8(k')^2}{9k^4}
-\frac{1}{6}
\right)\theta^3
+O(\theta^4) \right) \\
&= \frac{k}{2}\theta
+\frac{5k'}{3k}\theta^2
+
\left(
\frac{11k''}{6k^2}
-\frac{4(k')^2}{9k^3}
-\frac{k}{12}
\right)\theta^3
+O(\theta^4),
\end{aligned}$$
which gives (\ref{acca22}). \\
By using $k = \frac{1}{\rho},
k'=-\frac{\rho'}{\rho^2}, k''=
\frac{2(\rho')^2}{\rho^3}
-\frac{\rho''}{\rho^2}$, we obtain the equivalent formulas in terms of the radius of curvature (see (\ref{acca11RHO}), (\ref{acca12RHO}) and (\ref{acca22RHO})).
\end{proof}

\subsection{Proof of Lemma \ref{lem:local-determinant}} \label{sec:proof-local-determinant}

\begin{proof}[Proof of Lemma~\ref{lem:local-determinant}]
We first derive a local expansion for a generic short chord.
Set
\[
\eta =X-x>0
\qquad \text{ and } \qquad
G(x,\eta):=h(x,x+\eta).
\]
Throughout the local computation, $k$, $\rho$, $\mu$ and their
derivatives are evaluated at $x$. Taylor expansion of $\gamma$, together with the Frenet formulas (\ref{frenet}),
gives
\[
\|\gamma(x+\eta)-\gamma(x)\|^2
=
\eta^2-\frac{k^2}{12}\eta^4
-\frac{kk'}{12}\eta^5+O(\eta^6).
\]
Taking the square root and recalling that
$h(x,X)=-\|\gamma(X)-\gamma(x)\|$, we obtain
\[
G(x,\eta)
=
-\eta+\frac{k^2}{24}\eta^3
+\frac{kk'}{24}\eta^4+O(\eta^5).
\]
Thus, defining
\[
\mu:=\frac{k^2}{24}=\frac{1}{24\rho^2},
\]
we can write
\[
G(x,\eta)
=
-\eta+\mu\eta^3+\frac{\mu'}{2}\eta^4
+\eta^5\mathcal R(x,\eta),
\]
where $\mathcal R$ is smooth up to $\eta=0$.
In particular, the following differentiated expansions hold:
\[
\begin{aligned}
G_{xx}
&=\mu''\eta^3+\frac{\mu'''}{2}\eta^4+O(\eta^5),\\
G_{x\eta}
&=3\mu'\eta^2+2\mu''\eta^3+O(\eta^4),\\
G_{\eta\eta}
&=6\mu\eta+6\mu'\eta^2+O(\eta^3).
\end{aligned}
\]
\noindent Since $\eta=X-x$, the chain rule gives
\[
h_{11}=G_{xx}-2G_{x\eta}+G_{\eta\eta},
\qquad
h_{12}=G_{x\eta}-G_{\eta\eta},
\qquad
h_{22}=G_{\eta\eta}.
\]
Consequently,
\[
h_{11}h_{22}-h_{12}^2
=
G_{xx}G_{\eta\eta}-G_{x\eta}^2.
\]
Substituting the preceding expansions yields
\[
\begin{aligned}
h_{11}h_{22}-h_{12}^2
={}&
\bigl(6\mu\mu''-9(\mu')^2\bigr)\eta^4 +\bigl(3\mu\mu'''-6\mu'\mu''\bigr)\eta^5
+O(\eta^6).
\end{aligned}
\]
Using $\mu=1/(24\rho^2)$, a direct computation yields
\[
6\mu\mu''-9(\mu')^2
=
-\frac{\rho''}{48\rho^5},
\qquad \text{ and }
\qquad
3\mu\mu'''-6\mu'\mu''
=
\frac{5\rho'\rho''}{96\rho^6}
-\frac{\rho'''}{96\rho^5}.
\]
Therefore, we have that
\[
\begin{aligned}
h_{11}(x,X)h_{22}(x,X)-h_{12}(x,X)^2
={}&
-\frac{\rho''}{48\rho^5}\eta^4 +
\left(
\frac{5\rho'\rho''}{96\rho^6}
-\frac{\rho'''}{96\rho^5}
\right)\eta^5
+O(\eta^6).
\end{aligned}
\]
\noindent We now express this expansion in terms of the initial angle $\theta$.
The short-chord expansion (see (\ref{eta in funzione di theta})):
\[
\eta=2\rho\theta+\frac43\rho\rho'\theta^2+O(\theta^3)
\]
implies
\[
\begin{aligned}
\eta^4
&=16\rho^4\theta^4
+\frac{128}{3}\rho^4\rho'\theta^5+O(\theta^6) \qquad \text{ and } \qquad
\eta^5
&=32\rho^5\theta^5+O(\theta^6).
\end{aligned}
\]
Hence
\begin{equation*}
\begin{aligned}
h_{11}(x,X)h_{22}(x,X)-h_{12}(x,X)^2
={}&
-\frac{\rho''}{3\rho}\theta^4 +
\left(
\frac{7\rho'\rho''}{9\rho}
-\frac{\rho'''}{3}
\right)\theta^5
+O(\theta^6).
\end{aligned}
\end{equation*}
By smoothness and compactness of the boundary, the remainder in the previous expression
can be bounded uniformly with respect to the initial point.
\end{proof}

\end{appendices}

\bibliographystyle{plain}
\bibliography{bibliografia}

\end{document}